\UseRawInputEncoding
\documentclass[11pt,a4paper]{article}
\usepackage{amsmath,amssymb,amsthm}
\usepackage[margin=27mm,top=25mm,bottom=26mm]{geometry}
\usepackage{mathptmx,mathrsfs}
\usepackage{microtype}
\usepackage{xcolor,titlesec}
\usepackage{tikz}
\definecolor{linkblue}{RGB}{0,83,131}
\definecolor{headingred}{RGB}{166,37,36}
\usepackage[colorlinks=true,linkcolor=linkblue,citecolor=linkblue,urlcolor=linkblue,
  pdftitle={Global bifurcation of stationary capillary-gravity waves with a vortex spike}]{hyperref}
\numberwithin{equation}{section}
\newtheorem{theorem}{Theorem}[section]
\newtheorem{proposition}{Proposition}[section]
\newtheorem{lemma}{Lemma}[section]
\newtheorem{corollary}{Corollary}[section]
\theoremstyle{definition}
\newtheorem{remark}{Remark}[section]

\titleformat{\section}{\large\bfseries\color{headingred}}{\thesection.}{.48em}{}
\titleformat{\subsection}{\normalsize\bfseries}{\thesubsection.}{.48em}{}
\titlespacing*{\section}{0pt}{2.4ex plus .7ex minus .2ex}{1.3ex}
\titlespacing*{\subsection}{0pt}{2ex plus .5ex minus .2ex}{.8ex}
\titleformat{\part}[block]{\centering\large\bfseries\color{headingred}}
  {Part \thepart.}{.5em}{}
\titlespacing*{\part}{0pt}{3.2ex plus 1ex minus .2ex}{.5ex}
\newcommand{\dd}{\,\mathrm d}
\newcommand{\R}{\mathbb R}
\allowdisplaybreaks[2]
\title{Global bifurcation of stationary capillary-gravity waves with a spike vortex}
\author{Fei Xu, Xinyi Zhang and Yong Zhang}
\hypersetup{pdfauthor={Fei Xu, Xinyi Zhang and Yong Zhang}}
\date{}
\makeatletter
\renewcommand{\maketitle}{\par\noindent{\sffamily\LARGE\bfseries\raggedright
 \@title\par}\medskip\ifx\@author\@empty\else\noindent\textbf{\@author}\par\medskip\fi}
\makeatother
\renewenvironment{abstract}{\par\smallskip\hrule\medskip
  \noindent\textbf{Abstract}\par\nobreak\noindent\ignorespaces}
  {\par\medskip\hrule\smallskip}

\newcommand{\Om}{\Omega_\eta}
\newcommand{\X}{\mathscr X}
\newcommand{\Y}{\mathscr Y}
\newcommand{\F}{\mathscr F}
\newcommand{\M}{\mathcal M}
\newcommand{\Oset}{\mathcal O}
\newcommand{\Cwave}{\mathscr C}
\newcommand{\SD}{\Sigma_D}
\newcommand{\Bs}{\mathcal T_s}
\newcommand{\Gs}{\mathcal G}
\newcommand{\Ds}{\partial_s}
\newcommand{\spn}{\operatorname{span}}
\newcommand{\dist}{\operatorname{dist}}
\newcommand{\norm}[1]{\left\|#1\right\|}
\newcommand{\ip}[2]{\left\langle #1,#2\right\rangle}
\newcommand{\Acal}{\mathcal A}
\newcommand{\Zcal}{\mathcal Z}
\newcommand{\Wcal}{\mathcal W}
\newcommand{\Bcal}{\mathcal B}
\newcommand{\Rd}{\mathcal R_D}
\newcommand{\Jd}{\mathcal J_D}
\begin{document}
\maketitle
{\small\raggedright
 \noindent School of Mathematical Sciences, Jiangsu University, Zhenjiang, Jiangsu 212013, P.R. China\par
 \noindent \href{mailto:zhangyong@ujs.edu.cn}{\texttt{xufeiujs@126.com}} (F. Xu)\quad
  \href{mailto:3426248813@qq.com}{\texttt{3426248813@qq.com}} (X. Zhang) \quad \href{mailto:3426248813@qq.com}{\texttt{18842629891@163.com}} (Y. Zhang)\par}
\par\medskip

\begin{abstract}
For real-analytic vorticity laws and radial profiles that are
nondegenerate up to translations, we prove that the stationary
capillary--gravity waves constructed by Ehrnstr\"om, Walsh and Zeng \cite{EWZ}
lie on a global curve of finite-depth solitary waves. At one end
of this curve, the vorticity concentrates near a point midway
between the bed and the free surface. At the other end, the sum of the maximum fluid speed, the $H^1$
norm of the surface displacement and its $L^2$ norm with weight
$|x|$ tends to infinity, where the last term may be omitted
whenever the undisturbed depth does not exceed $\pi$ times the
capillary length.
\end{abstract}

\section{Introduction}\label{sec:intro}
In a two-dimensional body of water of finite depth, a steady
irrotational flow of finite energy with a free surface asymptotic
to a horizontal line is necessarily at rest. Allowing for vorticity
leads to a rather different picture. Ehrnstr\"om, Walsh and Zeng
\cite{EWZ} constructed stationary capillary--gravity waves whose
kinetic energy approaches a positive constant even as the surface
becomes exponentially close to flat. Nearly all of this energy is
concentrated in a small neighborhood of a point in the fluid.
We ask what becomes of these waves as one continues them away
from this singular limit.

\subsection{Main theorem}
We take the density of the fluid to be one and the undisturbed
depth to be two. In Cartesian coordinates $(x,y)$ the fluid occupies
the domain
\[
 \Om=\{(x,y)\in\R^2:-1<y<1+\eta(x)\},
 \qquad \eta(x)\to0\quad\text{as }|x|\to\infty .
\]
Let $g>0$ denote the gravitational acceleration and $\alpha^2>0$
the coefficient of surface tension. In terms of the stream function
$\Psi$, the velocity is $v=\nabla^\perp\Psi=(-\Psi_y,\Psi_x)$
and the vorticity is $\omega=\Delta\Psi$.
The kinematic conditions imply
that $\Psi$ is constant on each component of $\partial\Om$. The
difference of the two constants is the integral of $\Psi_y$ over
any vertical section. By Cauchy--Schwarz, a nonzero difference
would give infinite kinetic energy. We therefore set $\Psi=0$ on
both boundaries.

The steady vorticity equation $v\cdot\nabla\omega=0$ is satisfied
if $\omega$ is a function of $\Psi$. Following \cite{EWZ}, we take
$\omega=\delta^{-2}\gamma(\Psi)$ and seek solutions of
\begin{equation}\label{eq:problem}
 \begin{aligned}
 -\Delta\Psi+\delta^{-2}\gamma(\Psi)&=0 &&\text{in }\Om,\\
 \Psi&=0 &&\text{on }\partial\Om,\\
 g\eta-\alpha^2\left(\frac{\eta'}{\sqrt{1+\eta'^2}}\right)'
     &=-\tfrac12|\nabla\Psi|^2 &&\text{on }y=1+\eta(x).
 \end{aligned}
\end{equation}
We hold $g,\alpha$ and $\gamma$ fixed and vary $\delta>0$. Writing
$V(t)=\int_0^t\gamma(q)\dd q$, we recover the pressure from
$P=g(1-y)+\delta^{-2}V(\Psi)-\tfrac12|\nabla\Psi|^2$.
Indeed, $(v\cdot\nabla)v=\nabla(|v|^2/2)-\Delta\Psi\nabla\Psi$,
and $P=-\alpha^2\eta''/(1+\eta'^2)^{3/2}$ on the surface.
The energy relative to the rest state is
\begin{equation}\label{eq:energy}
 E=\frac12\int_{\Om}|\nabla\Psi|^2\dd x\dd y+
 \int_{\R}\left\{\frac g2\eta^2+
        \alpha^2\big(\sqrt{1+\eta'^2}-1\big)\right\}\dd x .
\end{equation}

Following \cite{EWZ}, we make the following assumptions on
$\gamma$ and on the limiting profile of the spike.
\begin{itemize}
 \item[(A)] $\gamma:\R\to\R$ is real analytic, $\gamma(0)=0$,
 $\gamma'(0)=1$, and there is a nonzero radial solution
 $U$ of $\Delta U=\gamma(U)$ on $\R^2$ with $U,\nabla U\to0$
 at infinity.
 \item[(B)] The kernel of $-\Delta+\gamma'(U):H^2(\R^2)\to L^2(\R^2)$
 is $\spn\{U_x,U_y\}$.
\end{itemize}
We strengthen the regularity hypothesis in \cite{EWZ} to real
analyticity for the continuation argument. For instance, one may take $\gamma(t)=t-t^3$ and $U$ the
positive ground state of $-\Delta U+U=U^3$ \cite[Lemma 2.1]{CGNT}.

As in \cite{EWZ}, let $Z=\mathrm{id}+\Gamma=X+iY$ map the strip
$\Sigma=\R\times(-1,1)$ conformally onto $\Om$, with $Z(-i)=-i$.
Writing $\zeta=\xi+i\beta$ and $\Gamma=\Gamma_1+i\Gamma_2$, put
\begin{equation}\label{eq:unknowns}
 \varphi=\Psi\circ Z,\qquad
 \rho=\Gamma_2(\cdot,1),\qquad
 \eta(X(\xi,1))=\rho(\xi),
\end{equation}
Here $\varphi,\rho$ correspond to $\Phi,\Gamma_{\mathrm s}$ in
\cite{EWZ}. Let $\mathcal N$ have Fourier symbol $|k|\coth(2|k|)$,
with value $1/2$ at zero. Denoting evenness in the horizontal
variable by the subscript $e$, set
\begin{equation}\label{eq:spaces}
 \begin{aligned}
 \X_c&=(H^4_e(\Sigma)\cap H^1_0(\Sigma))\times H^4_e(\R),\\
 \Y_c&=H^2_e(\Sigma)\times H^2_e(\R),\\
 \Oset_c&=\{(\varphi,\rho,\delta)\in\X_c\times(0,\infty):
                   \inf_\R(1+\mathcal N\rho)>0\}.
 \end{aligned}
\end{equation}
We call a wave \emph{regular} if the derivative of the operator
$\F^c$ in \eqref{eq:Fc} with respect to $(\varphi,\rho)$ is an
isomorphism from $\X_c$ onto $\Y_c$. For later use, write
\begin{equation}\label{eq:control}
 \M=\|v\|_{L^\infty(\Om)}+\|\eta\|_{H^1(\R)},\qquad
 \mathcal I(\eta)=\int_{\R}|x|\eta(x)^2\dd x .
\end{equation}

\begin{theorem}[Global continuation of a vortex spike]\label{thm:global}
Suppose that {\rm(A)} and {\rm(B)} hold. There exists a continuous curve
\[
 \Cwave=\{(\varphi(t),\rho(t),\delta(t)):t\in\R\}\subset\Oset_c
\]
of nontrivial zeros of \eqref{eq:Fc} which admits a real analytic
reparametrization locally at each point. The curve is not a closed loop.
The waves are smooth and of finite energy, with $\eta<0$. Both the
vorticity and the surface displacement decay exponentially at infinity.
If $U>0$, then $\Psi>0$ throughout the fluid on the entire curve.

At the negative end the curve is a regular graph over
$0<\delta<\delta_0$ for some $\delta_0>0$, with $\delta(t)\to0$
as $t\to-\infty$. Writing $U_\delta=U(\cdot/\delta)$, we have
\begin{equation}\label{eq:spikelimit}
 \|\Psi-U_\delta\|_{L^\infty(\Om)}
   +\|\nabla(\Psi-U_\delta)\|_{L^2(\Om)}=O(e^{-1/\delta}),
 \qquad
 \|\eta\|_{H^4(\R)}=O(\delta^{-3}e^{-2/\delta}).
\end{equation}
In particular $E\to\frac12\|\nabla U\|_{L^2(\R^2)}^2$.

At the other end of the curve,
\begin{equation}\label{eq:single}
 \lim_{t\to+\infty}
 \left(\|v(t)\|_{L^\infty(\Omega_{\eta(t)})}
        +\|\eta(t)\|_{H^1(\R)}
        +\big\||x|^{1/2}\eta(t)\big\|_{L^2(\R)}\right)=\infty .
\end{equation}
If $\alpha/\sqrt g\ge 2/\pi$, the last term in \eqref{eq:single}
may be omitted.
\end{theorem}

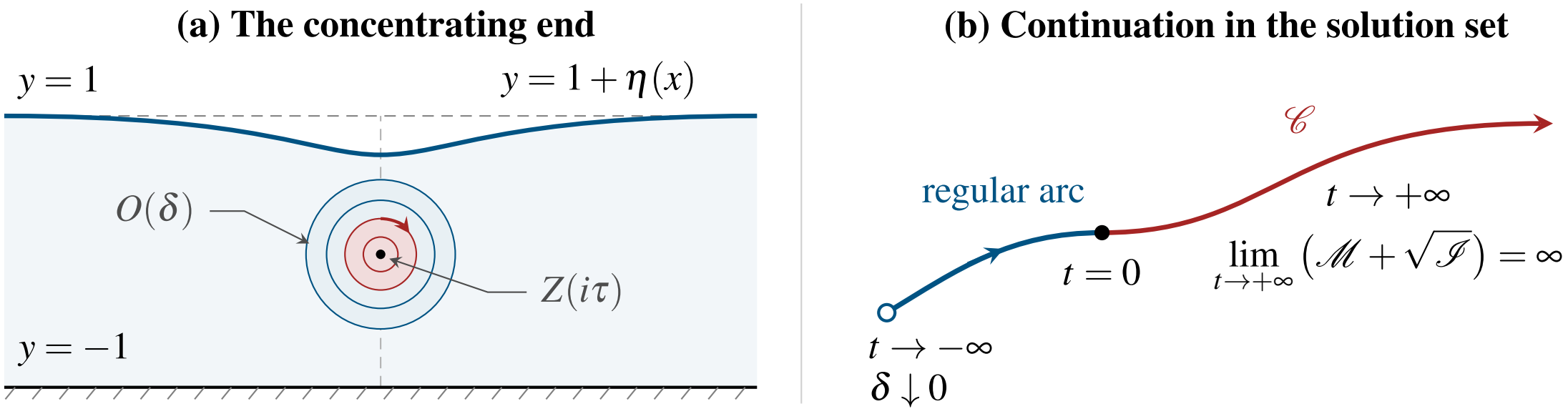
\begin{figure}[htbp]
\centering
\begin{tikzpicture}[x=1cm,y=1cm,>=stealth,font=\small]
 \begin{scope}
  \node[font=\small\bfseries] at (3.53,3.58) {(a) The concentrating end};
  \path[fill=linkblue!5] (0,.25)--(0,2.76)
    .. controls (2.40,2.76) and (2.85,2.40) .. (3.48,2.40)
    .. controls (4.11,2.40) and (4.56,2.76) .. (6.96,2.76)
    --(6.96,.25)--cycle;
  \draw[black!48,densely dashed] (0,2.76)--(6.96,2.76);
  \draw[black!30,densely dashed] (3.48,.25)--(3.48,2.76);
  \draw[linkblue,very thick] (0,2.76)
    .. controls (2.40,2.76) and (2.85,2.40) .. (3.48,2.40)
    .. controls (4.11,2.40) and (4.56,2.76) .. (6.96,2.76);
  \draw[thick] (0,.25)--(6.96,.25);
  \foreach \x in {0.1,0.35,...,6.96}
    \draw[black!50,thin] (\x,.25)--+(-.09,-.11);
  \node[above] at (.51,2.78) {$y=1$};
  \node[above] at (5.50,2.78) {$y=1+\eta(x)$};
  \node[above] at (.65,.31) {$y=-1$};
  \fill[linkblue!9] (3.48,1.48) circle (.69);
  \fill[headingred!16] (3.48,1.48) circle (.33);
  \foreach \r in {.16,.33}
     \draw[headingred,thin] (3.48,1.48) circle (\r);
  \foreach \r in {.50,.69}
     \draw[linkblue,thin] (3.48,1.48) circle (\r);
  \draw[->,headingred,thick] (3.48,1.81) arc (90:36:.33);
  \fill (3.48,1.48) circle (1.25pt);
  \draw[black!70,<-] (3.56,1.44)--(4.47,1.13)--(4.83,1.13)
     node[right] {$Z(i\tau)$};
  \draw[black!70,<-] (2.82,1.58)--(2.22,1.88)--(1.90,1.88)
     node[left] {$O(\delta)$};
 \end{scope}
 \draw[black!18] (7.37,.10)--(7.37,3.80);
 \begin{scope}[xshift=7.8cm]
  \node[font=\small\bfseries] at (3.50,3.58) {(b) Continuation in the solution set};
  \draw[linkblue,line width=1.35pt] (.36,.94)
     .. controls (1.03,1.35) and (1.50,1.68) .. (2.35,1.68);
  \draw[linkblue,fill=white,thick] (.36,.94) circle (2.15pt);
  \draw[linkblue,->,line width=1.1pt] (1.11,1.39)--(1.44,1.53);
  \draw[headingred,line width=1.25pt,->] (2.35,1.68)
     .. controls (3.96,1.68) and (4.04,2.69) .. (6.52,2.69);
  \fill (2.35,1.68) circle (2pt);
  \node[below] at (2.35,1.57) {$t=0$};
  \node[above,linkblue] at (1.44,1.75) {regular arc};
  \node[above,headingred] at (4.18,2.47) {$\mathscr C$};
  \node[below right,align=left] at (.06,.86)
      {$t\to-\infty$\\[-1pt]$\delta\downarrow0$};
  \node[below,align=center] at (5.00,2.27)
      {$t\to+\infty$\\[4pt]$\displaystyle\lim_{t\to+\infty}
       \big(\M+\sqrt{\mathcal I}\big)=\infty$};
 \end{scope}
\end{tikzpicture}
\caption{The two ends of the curve in Theorem~\ref{thm:global}.
In (a) the depression and the vortex core are enlarged. The center
of the approximate spike is $Z(i\tau)$, with $\tau=\delta s_D$ as in
Proposition~\ref{prop:root}. In (b) the open circle represents the
singular limit $\delta\downarrow0$. The arrows indicate only the direction
of continuation.}\label{fig:global}
\end{figure}

At the concentrating end of $\Cwave$, the speed is already unbounded
as $\delta\downarrow0$. Indeed, by \eqref{eq:spikelimit} the stream
function changes by an amount bounded away from zero over a distance
of order $\delta$. The assertion in \eqref{eq:single} concerns the
opposite end of the curve (see Figure~\ref{fig:global}).

The quantity $g\mathcal I(\eta)/2$ is the first absolute moment of
the gravitational potential energy about the line $x=0$. Exponential
decay makes it finite for each wave. To see why it enters the theorem,
consider two disturbances of fixed shape moving apart symmetrically
about the origin. Their combined $H^1$ norm can stay bounded while
the moment tends to infinity. A bound on the moment thus gives
information on the location of the waves.

The condition on the capillary length $\alpha/\sqrt g$ arises from
a comparison of the two decay rates
\begin{equation}\label{eq:rates}
 a=\frac{\sqrt g}{\alpha},\qquad
 b(\delta)=\sqrt{\delta^{-2}+\frac{\pi^2}{4}} .
\end{equation}
The first comes from the Green function of
$g-\alpha^2\partial_x^2$ and the second from the lowest transverse
Dirichlet mode of $-\Delta+\delta^{-2}$ on $\Sigma$. When
$\alpha/\sqrt g\ge 2/\pi$, we have $a\le\pi/2<b(\delta)$ for every
$\delta>0$. This ordering allows us to rule out separation directly
by evaluating the flow force between the disturbances.

\subsection{Relation to earlier work}
A natural way of localizing the vorticity is to confine it to a
bounded subset of the fluid. Shatah, Walsh and Zeng \cite{SWZ}
constructed capillary--gravity waves carrying a point vortex or
a vortex patch and obtained a global continuum in the periodic
point vortex problem. Varholm \cite{Varholm} treated point vortices
in finite depth. For pure gravity waves, Chen, Varholm, Walsh and
Wheeler \cite{CVWW} obtained a global curve of solitary waves with
a submerged point vortex. They also showed how to replace the
point vortex by a hollow vortex at suitable points on the curve.

The concentration in \cite{EWZ} is of a different kind. Even for
the positive ground state in the cubic example above, the vorticity
changes sign within the spike. In the limit it vanishes as a measure,
although the kinetic energy has a nonzero limit. The construction
in \cite{EWZ} relates these waves to spike solutions of singularly
perturbed elliptic equations. More recently, Fan, Wang and Zheng
\cite{FWZ} constructed waves with several vertically aligned spikes
of alternating sign. Here we start with a single spike. We impose
no condition on the number or location of critical points of the
stream function farther along the curve.

\subsection{Outline of the proof}
The first difficulty is to find a point from which to continue.
For each $\delta>0$ the linearization at rest is invertible, while
at $\delta=0$ the equations are singular. We begin instead at a
small nontrivial wave. To do so we must understand the linearization
of the coupled problem at that wave.

The reason this requires some care can already be seen in the
limiting problem on the plane. Evenness in $x$ eliminates $U_x$
from the kernel in {\rm(B)}, but leaves $U_y$. In a strip the
vertical position of the spike is determined by the influence of
the two boundaries, which is exponentially small. Following
\cite{EWZ}, we obtain a scalar equation for this position by
comparing the kinetic energies on the bed and the surface. For
continuation it is crucial to estimate also the derivative of the
balance with respect to the position. Its leading term shows that
the zero is simple.

In Section~\ref{sec:form} we give the conformal formulation and
derive estimates for the change of variables. Sections~\ref{sec:spike}
and \ref{sec:reduction} are devoted to the reflected approximations
and the equation for the center. In Section~\ref{sec:regular} we
prove that the resulting waves form a regular analytic arc and that
horizontal translation accounts for the entire kernel when the
symmetry restriction is removed. We also identify this arc with
the small waves of \cite{EWZ}.

The second difficulty is compactness on the unbounded strip.
For the waves in \cite{CVWW}, a sign condition on the vertical
velocity is central to the compactness argument. Here such a
condition is precluded by Lemma~\ref{lem:depression}. In
Section~\ref{sec:compact} we study the possible loss of compactness
by translation, using the flow force and the rates in \eqref{eq:rates}.
Finally, in Section~\ref{sec:global} we apply the global implicit
function theorem of Chen, Walsh and Wheeler \cite[Theorem B.1]{CWW}.
We work in a space with a weight on the stream function alone.
The surface equation then yields just the decay needed to recover
compactness. After excluding the remaining alternatives, we
express the resulting blowup in terms of the physical quantities
in \eqref{eq:single}.

In what follows $C$ denotes a positive constant which may change from
line to line. Dependence on $g,\alpha,\gamma$ and $U$ is suppressed.
The notation $A\lesssim B$ means $A\le CB$, and $A\asymp B$ means
that both $A\lesssim B$ and $B\lesssim A$ hold. All the spaces in the
paper are real unless otherwise indicated.

\section{Reformulation}\label{sec:form}
We begin by writing \eqref{eq:problem} on the strip $\Sigma$.
Since the principal part of the equation for $\Psi$ is the Laplacian,
it is natural to make a conformal change of variables as in
\cite[Section 2]{EWZ}. For the construction of the small waves we
shall further rescale the strip and introduce a boundary correction
to the spike. For the continuation argument we retain the original
scale. In particular, we shall need estimates on the conformal map
that hold even for large waves.

\subsection{Parametrization of the fluid domain}\label{sec:conformal}
In the notation of \eqref{eq:unknowns}, we seek a holomorphic
mapping $Z(\zeta)=\zeta+\Gamma(\zeta)$ satisfying
\[
  \Gamma(-\overline\zeta)=-\overline{\Gamma(\zeta)},\qquad
  \Gamma_2(\cdot,-1)=0,\qquad \Gamma_2(\cdot,1)=\rho .
\]
In particular, $\Gamma_1$ is odd and $\Gamma_2$ even in $\xi$.
Thus the trace $\rho$ determines $\Gamma$ uniquely once we require
$\Gamma_2$ to have finite Dirichlet energy. Indeed, writing
$\mathcal H\rho$ for the harmonic extension of $\rho$ which vanishes
on the bed, we have $\Gamma_2=\mathcal H\rho$ and
\begin{equation}\label{eq:DN}
 \begin{aligned}
 \widehat{\mathcal H\rho}(k,\beta)
    &=\frac{\sinh(|k|(\beta+1))}{\sinh(2|k|)}\,\widehat\rho(k),\\
 \Gamma_1(\xi,\beta)&=\int_0^\xi\partial_\beta
                         \mathcal H\rho(q,\beta)\dd q,\qquad
 \Gamma'=\partial_\beta\mathcal H\rho+i\partial_\xi\mathcal H\rho .
 \end{aligned}
\end{equation}
The first formula follows by taking the Fourier transform of
the Dirichlet problem in $\xi$, with the quotient interpreted as
$(\beta+1)/2$ at $k=0$. The remaining formulas follow from symmetry
and the Cauchy--Riemann equations. Conversely, differentiating the
integral in $\beta$ gives $-\partial_\xi\mathcal H\rho$ by harmonicity
and the fact that $\partial_\xi\mathcal H\rho(0,\beta)=0$.
In particular, $\mathcal N$ is the Dirichlet--Neumann operator for
the strip with homogeneous Dirichlet data on the lower edge.
By \eqref{eq:DN} and Plancherel's identity,
\[
 \partial_\beta\mathcal H\rho(\cdot,1)=\mathcal N\rho,\quad
 \|\mathcal H\rho\|_{H^4(\Sigma)}+
 \|\Gamma'\|_{H^3(\Sigma)}+\|\mathcal N\rho\|_{H^3(\R)}
 \le C\|\rho\|_{H^4(\R)} .
\]
Observe that we impose no $L^2$ condition on $\Gamma_1$ itself.
Even when $\rho$ decays exponentially, the two limits of $\Gamma_1$
at infinity can differ, as we shall see in Corollary~\ref{cor:shift}.

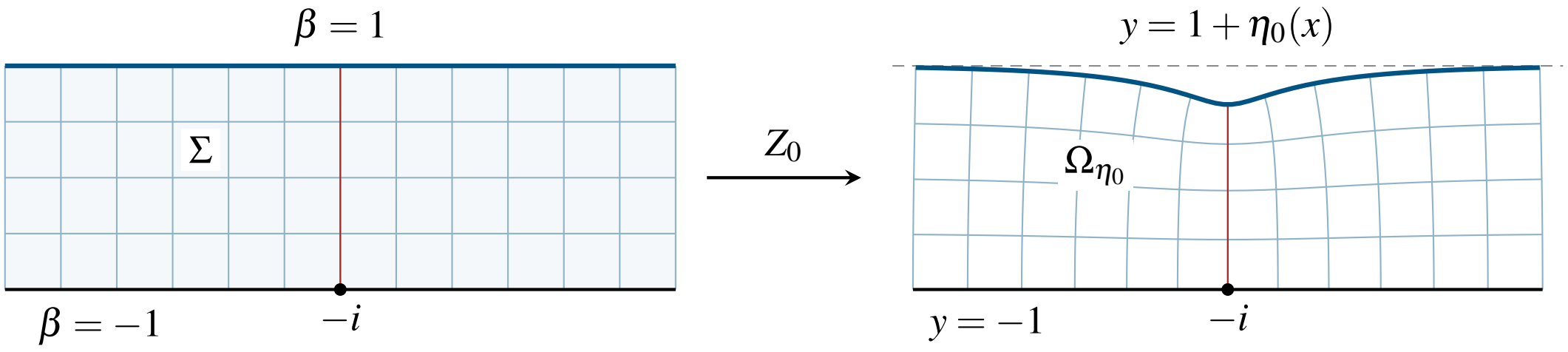
\begin{figure}[htbp]
\centering
\begin{tikzpicture}[x=1cm,y=1cm,font=\small,>=stealth]
 \def\zp#1{exp(1.04719755*(#1))}
 \def\zm#1{exp(-1.04719755*(#1))}
 \def\zd#1#2{(\zp{#1}+\zm{#1}+2*cos(60*((#2)+1)))}
 \def\zx#1#2{(#1)-.2*(\zp{#1}-\zm{#1})/\zd{#1}{#2}}
 \def\zy#1#2{(#2)-.4*sin(60*((#2)+1))/\zd{#1}{#2}}
 \begin{scope}
  \path[fill=linkblue!4] (-3,-1) rectangle (3,1);
  \foreach \q in {-3,-2.5,...,3}
      \draw[linkblue!44,thin] (\q,-1)--(\q,1);
  \foreach \b in {-.5,0,.5}
      \draw[linkblue!44,thin] (-3,\b)--(3,\b);
  \draw[headingred] (0,-1)--(0,1);
  \draw[thick] (-3,-1)--(3,-1);
  \draw[linkblue,very thick] (-3,1)--(3,1);
  \fill (0,-1) circle(1.6pt) node[below] {$-i$};
  \node[above] at (0,1.04) {$\beta=1$};
  \node[below] at (-2.15,-1.02) {$\beta=-1$};
  \node[fill=white,inner sep=2pt] at (-1.25,.25) {$\Sigma$};
 \end{scope}
 \draw[->,thick] (3.28,0)--(4.66,0) node[midway,above] {$Z_0$};
 \begin{scope}[xshift=7.94cm]
  \draw[black!45,densely dashed] (-3,1)--(3,1);
  \foreach \b in {-.5,0,.5}
      \draw[linkblue!44,thin] plot[domain=-3:3,samples=33,variable=\u]
        ({\zx{\u}{\b}},{\zy{\u}{\b}});
  \foreach \q in {-3,-2.5,...,3}
      \draw[linkblue!44,thin] plot[domain=-1:1,samples=16,variable=\u]
        ({\zx{\q}{\u}},{\zy{\q}{\u}});
  \draw[headingred] (0,-1)--(0,.65359);
  \draw[thick] ({\zx{-3}{-1}},-1)--({\zx{3}{-1}},-1);
  \draw[linkblue,very thick] plot[domain=-3:3,samples=50,variable=\u]
        ({\zx{\u}{1}},{\zy{\u}{1}});
  \fill (0,-1) circle(1.6pt) node[below] {$-i$};
  \node[above] at (0,1.04) {$y=1+\eta_0(x)$};
  \node[below] at (-2.15,-1.02) {$y=-1$};
  \node[fill=white,inner sep=1.5pt] at (-1.18,.11) {$\Omega_{\eta_0}$};
 \end{scope}
\end{tikzpicture}
\caption{A conformal grid for $Z_0(\zeta)=\zeta-\tfrac15
\tanh(\pi(\zeta+i)/6)$. Here $|Z_0'-1|\le2\pi/15<1$ on the strip.
The map fixes $-i$ and takes the upper edge of $\Sigma$ to a graph.
The profile $\eta_0$ serves only to illustrate the change of
variables.}\label{fig:map}
\end{figure}

The image of the upper edge is parametrized by
$\xi\mapsto(X(\xi,1),1+\rho(\xi))$ (see Figure~\ref{fig:map}).
For later use, set
\begin{equation}\label{eq:metric}
 X_+=X(\cdot,1),\qquad A=X_+'=1+\mathcal N\rho,\qquad
 J=|Z'(\cdot,1)|^2=A^2+\rho'^2 .
\end{equation}
\begin{lemma}\label{lem:injective}
For each $(\varphi,\rho,\delta)\in\Oset_c$, the map $Z$ defined
by \eqref{eq:DN} takes $\Sigma$ conformally onto $\Om$, where
$\eta=\rho\circ X_+^{-1}$. Moreover,
\[
 \inf_{\overline\Sigma}\Re Z'\ge\min\{1,\inf A\}>0,\qquad
 Z'(\xi+i\beta)\to1\quad (|\xi|\to\infty)
\]
uniformly in $\beta$. Both $Z$ and its inverse are Lipschitz.
\end{lemma}
\begin{proof}
The assertion at infinity follows from $\Gamma'\in H^3(\Sigma)$
and Sobolev embedding on translates of a fixed rectangle. Now
$X_\xi=Y_\beta$ is harmonic, equals $A$ on the upper edge and has
vanishing normal derivative on the bed since $Y$ is constant there.
Reflecting evenly across the bed and applying the minimum principle
on truncated strips gives $X_\xi\ge c:=\min\{1,\inf A\}>0$.
For distinct $\zeta_1,\zeta_2\in\overline\Sigma$, integration along
the segment joining them yields
\[
 \Re\frac{Z(\zeta_2)-Z(\zeta_1)}{\zeta_2-\zeta_1}\ge c .
\]
This proves injectivity and the Lipschitz bound for the inverse.
The corresponding bound for $Z$ follows from boundedness of $Z'$.

It remains to determine the image of the strip. Fix $x\in\R$.
For each $\beta$ there is a unique $\xi$ with $X(\xi,\beta)=x$,
and along this curve
\[
 \left.\frac{\dd Y}{\dd\beta}\right|_{X=x}
   =\frac{|Z'|^2}{X_\xi}\ge c .
\]
As $\beta$ increases from $-1$ to $1$, $Y$ therefore increases
from $-1$ to $1+\rho(X_+^{-1}(x))$. This proves the assertion and
also gives $\inf(2+\eta)\ge 2c$.
\end{proof}

\subsection{The equations on the fixed strip}
Pulling back the stream function by $Z$ as in \eqref{eq:unknowns}
gives $\Delta\varphi=|Z'|^2(\Delta\Psi)\circ Z$ and
$|\nabla\varphi|^2=|Z'|^2|\nabla\Psi|^2\circ Z$. Since $\varphi$
vanishes on the upper edge, $\varphi_\xi(\cdot,1)=0$. On the other
hand, differentiating $\eta\circ X_+=\rho$ gives
\[
 \eta'(X_+)=\rho'/A,\qquad
 \left(\frac{\eta'}{\sqrt{1+\eta'^2}}\right)'(X_+)
  =\frac{A\rho''-\rho'A'}{J^{3/2}}
  =\frac{\Im(\Gamma''\overline{1+\Gamma'})}{|1+\Gamma'|^3}
       \bigg|_{\beta=1}.
\]
Incorporating the Dirichlet conditions in the definition of $\X_c$,
we can thus write \eqref{eq:problem} as the operator equation
\begin{equation}\label{eq:Fc}
 \begin{aligned}
 \F^c_1(\varphi,\rho,\delta)
   &:=-\Delta\varphi+\delta^{-2}|1+\Gamma'|^2\gamma(\varphi)=0
                              &&\text{in }\Sigma,\\
 \F^c_2(\varphi,\rho,\delta)
   &:=g\rho-\alpha^2\frac{A\rho''-\rho'\mathcal N\rho'}{J^{3/2}}
                         +\frac{\varphi_\beta(\cdot,1)^2}{2J}=0
                              &&\text{on }\R .
 \end{aligned}
\end{equation}
The subscripts on $\F^c$ refer to its two components. Notice that
this formulation places no sign condition on either component of
the velocity. Given a zero of $\F^c$ in $\Oset_c$, we recover
$\eta$ from Lemma~\ref{lem:injective} and put $\Psi=\varphi\circ Z^{-1}$.
The velocity and vorticity are then given by
\[
 (v_1+iv_2)\circ Z=i\,\frac{\varphi_\xi+i\varphi_\beta}{\overline{Z'}},
 \qquad \omega\circ Z=\frac{\Delta\varphi}{|Z'|^2}
                        =\delta^{-2}\gamma(\varphi).
\]
By conformal invariance of the Dirichlet integral, the kinetic
energy is $\frac12\int_\Sigma|\nabla\varphi|^2$. The remaining
terms in \eqref{eq:energy} sum to
\[
 \int_\R\left\{\tfrac g2\rho^2 A+
                \alpha^2(\sqrt J-A)\right\}\dd\xi .
\]

\begin{lemma}\label{lem:analytic}
The mapping $\F^c:\Oset_c\to\Y_c$ is real analytic and
$D_{(\varphi,\rho)}\F^c(0,0,\delta):\X_c\to\Y_c$ is an
isomorphism for every $\delta>0$.
\end{lemma}
\begin{proof}
We work in the Banach algebras $H^2(\Sigma)$ and $H^2(\R)$
with constants adjoined. By \eqref{eq:DN}, the maps sending
$\rho$ to $\Gamma'$, $\mathcal N\rho$ and $\mathcal N\rho'$ are
bounded into the respective algebras, while the trace of
$\varphi_\beta$ belongs to $H^{5/2}(\R)$. Since $\inf J>0$,
differentiation shows that the negative powers of $J$ belong to
the algebra. Their analytic dependence on $J$ follows locally from
the binomial series.

To treat the vorticity term, fix $p\in H^4(\Sigma)$ and a compact
interval containing both its range and zero in its interior.
By (A), $\sup|\gamma^{(j)}|\le CA^j j!$ on this interval
for all $j$. The chain rule, applied up to order two, bounds
$\gamma^{(j)}(p)/j!$ in the algebra with constants by
$C_p(1+j)^3 A_1^j$ for a suitable $A_1$. For the $L^2$ estimate
of the nonconstant part subtract the value at zero and use the
mean value theorem. Thus the Taylor series in a sufficiently small
$H^4$ increment converges in $H^2$, since $\gamma(0)=0$.
This proves analyticity. At the rest state the derivative is
diagonal with entries $-\Delta+\delta^{-2}$ subject to homogeneous
Dirichlet conditions and $g-\alpha^2\partial_\xi^2$. Coercivity and
elliptic regularity give the desired isomorphisms.
\end{proof}

\subsection{Rescaling and boundary correction}\label{sec:rescale}
To study the wave on the scale of the spike, let $D=1/\delta$
and dilate $\Sigma$ to $\SD=\R\times(-D,D)$. In this subsection
and the next, $X$ denotes the rescaled horizontal variable.
With $(X,t)\in\SD$, put
\begin{equation}\label{eq:coord}
 u(X,t)=\varphi(\delta X,\delta t),\qquad
 r(X)=\delta^{-1}\rho(\delta X),\qquad
 T_r(X+it)=\delta^{-1}Z(\delta(X+it)).
\end{equation}
As before, write $T_r=\mathrm{id}+\Gamma_D[r]$ and
$\mathcal H_D r=\Im\Gamma_D[r]$. Formula \eqref{eq:DN} for the
harmonic extension holds with $\beta+1$ and $2$ replaced by $t+D$
and $2D$, respectively. We use the notation
\[
 \mathcal N_D=|\partial_X|\coth(2D|\partial_X|),\qquad
 a_r=1+\mathcal N_Dr,\qquad j_r=|T_r'|^2,\qquad
 j_r^+=j_r(\cdot,D)=a_r^2+r'^2 .
\]
The symbol of $\mathcal N_D$ takes the value $1/(2D)$ at zero.
Multiplying both equations of \eqref{eq:Fc} by $\delta^2$ gives
\begin{equation}\label{eq:scaled}
 \begin{aligned}
 \Acal_D(u,r)&:=-\Delta u+j_r\gamma(u)=0 &&\text{in }\SD,\\
 u&=0 &&\text{on }t=\pm D,\\
 \Bcal_D(u,r)&:=gD^{-3}r-\alpha^2D^{-1}
   \frac{a_r r''-r'\mathcal N_Dr'}{(j_r^+)^{3/2}}
     +\frac{u_t(\cdot,D)^2}{2j_r^+}=0 &&\text{on }\R .
 \end{aligned}
\end{equation}
Indeed, under \eqref{eq:coord} the curvature is multiplied by $D$
and the kinetic term by $D^2$ before we multiply through by $\delta^2$.

The profile $U$ in (A) need not vanish on the edges of $\SD$.
To correct its boundary values, we use the fact that
$-\Delta+\gamma'(U)$ approaches $1-\Delta$ at infinity.
Given traces $f=(f_+,f_-)$ at $t=\pm D$, let $f^{\rm bc}$ be
the finite energy solution of $(1-\Delta)f^{\rm bc}=0$ on $\SD$
with these data. Writing $\langle k\rangle=(1+k^2)^{1/2}$, we obtain
\begin{equation}\label{eq:bc}
 \widehat{f^{\rm bc}}(k,t)
  =\frac{\sinh(\langle k\rangle(D+t))\widehat f_+(k)
            +\sinh(\langle k\rangle(D-t))\widehat f_-(k)}
          {\sinh(2D\langle k\rangle)} .
\end{equation}
For $D\ge1$ this defines a bounded map from
$H^{7/2}(\partial\SD)$ into $H^4(\SD)$ uniformly in $D$.
Indeed $j$ vertical derivatives of the two coefficients are bounded
by $C_j\langle k\rangle^j\exp(-\langle k\rangle(D\mp t))$,
respectively. Integration of their squares in $t$ gains a factor
$\langle k\rangle^{-1}$, proving the assertion by Plancherel.

\subsection{The perturbed equations}
The vertical position of the spike will be determined as part
of the solution. A translation by $\tau$ in $\Sigma$ corresponds
to a translation by $s=\tau/\delta$ in $\SD$. Let
$U_0(X,t)=U(X,t-s)$ and denote by $U_0^{\rm bc}$ the extension
\eqref{eq:bc} of its traces. Following \cite{EWZ}, we seek $u$ of
the form
\[
 u=U_0-U_0^{\rm bc}+w,\qquad
 w\in\Zcal_D^4,\qquad
 \Zcal_D^k=H_e^k(\SD)\cap H^1_0(\SD)\quad(k\ge1).
\]
It is convenient to factor out the linearized surface operator
$B_D=gD^{-3}-\alpha^2D^{-1}\partial_X^2$. To this end, set
\[
 \mathcal P_D(r)h=
 \left[gD^{-3}-\frac{\alpha^2D^{-1}}{(j_r^+)^{3/2}}
       (a_r\partial_X^2-r'\mathcal N_D\partial_X)\right]B_D^{-1}h .
\]
Since $B_D^{-1}:H^2\to H^4$ is bounded for fixed $D$,
$\mathcal P_D(0)=I$ and $\mathcal P_D$ is analytic near zero.
In fact $\|\mathcal P_D(r)-I\|_{H^2\to H^2}\le C\|r\|_{H^4}$
for $D\ge1$ and $\|r\|_{H^4}$ small. This follows from the
uniform multiplier bounds for $D^{-1}\partial_X^2 B_D^{-1}$ and
$D^{-1}\mathcal N_D\partial_X B_D^{-1}$, using
$|k|\coth(2D|k|)\le |k|+(2D)^{-1}$.
It follows that $\mathcal P_D(r)$ is invertible for small $r$.
Substituting our expression for $u$ into \eqref{eq:scaled} and
applying this inverse to the surface equation gives
\begin{equation}\label{eq:perturbed}
 \begin{aligned}
 (-\Delta+\gamma'(U_0))w+
       j_r\gamma(u)-\gamma(U_0)-\gamma'(U_0)w+U_0^{\rm bc}&=0,\\
 B_Dr+\mathcal P_D(r)^{-1}
       \left(\frac{u_t(\cdot,D)^2}{2j_r^+}\right)&=0 .
 \end{aligned}
\end{equation}
Here we used $\Delta U_0^{\rm bc}=U_0^{\rm bc}$, which accounts
for the sign of the last term in the first equation. This is the
formulation of \cite[Section 2.3]{EWZ} with a further rescaling of
the surface variable. In Section~\ref{sec:spike} we shall use a sum
of reflections to correct the boundary values of $U_0$. This amounts
to adding a known function of zero trace to $w$. In the global
argument we return to \eqref{eq:Fc}, which requires no assumption
on the invertibility of $\mathcal P_D(r)$.

\subsection{Physical derivatives and strict depression}
In the compactness argument we shall translate waves in the
physical horizontal variable $x$. For this purpose it is convenient
to map each vertical section of the fluid onto $(0,1)$. Set
\begin{equation}\label{eq:vertical}
 S=\R\times(0,1),\qquad H=2+\eta,\qquad
 p(x,z)=\Psi(x,-1+zH(x)).
\end{equation}
Denote by $\X$ the space of pairs
$(p,\eta)\in(H^4_e(S)\cap H^1_0(S))\times H^4_e(\R)$, and by
$\Oset$ the triples with such a pair, $\inf H>0$ and $\delta>0$.
For nonsymmetric translated limits the subscript $e$ is omitted.
Let us verify that a zero of $\F^c$ in $\Oset_c$ gives a solution
in $\Oset$. Since $X_+'-1\in H^3(\R)$ and $X_+'\ge c>0$, changing
variables in $\eta\circ X_+=\rho$ yields $\eta\in H^4(\R)$.
In real coordinates $\nabla Z-I\in H^3(\Sigma)$ and $|Z'|\ge c$.
Differentiating $Z^{-1}\circ Z=\mathrm{id}$ thus gives bounded
first and second derivatives of $Z^{-1}$ and square integrable
third and fourth derivatives. The map $(x,z)\mapsto(x,-1+zH(x))$
satisfies the same estimates. In the chain rule through order four,
a derivative of order three or four occurs only as a factor multiplying
bounded derivatives of order at most two. Hence a change of variables
gives $p\in H^4(S)$. In particular, the physical derivatives are
\[
 (\Psi_x,\Psi_y)(x,-1+zH)=
   \left(p_x-\frac{zH'}{H}p_z,\frac{p_z}{H}\right).
\]
The following observations are independent of symmetry. By Sobolev
embedding on translates of a fixed rectangle, $p$ and its derivatives
of order at most two tend to zero uniformly as $|x|\to\infty$.
The same holds for $\eta$ and its first three derivatives. The
Sobolev bounds and the change of variables above also show that
each term in \eqref{eq:energy} is finite.

\begin{lemma}\label{lem:depression}
Every nontrivial wave satisfies $-2<\eta<0$. If the wave is even,
the vertical velocity cannot be strictly positive or strictly
negative throughout $\Om\cap\{x>0\}$.
\end{lemma}
\begin{proof}
A positive maximum of $\eta$ is excluded by the last equation of
\eqref{eq:problem}. Put $h=-\eta$. Then
\[
 -h''+a^2(1+h'^2)^{3/2}h=
       \frac{(1+h'^2)^{3/2}}{2\alpha^2}|\nabla\Psi(x,1-h)|^2 .
\]
If $h$ vanishes somewhere, it vanishes everywhere by the strong
minimum principle. Both $\Psi$ and its normal derivative then
vanish on the line $y=1$. Extend $\Psi$ by zero across this line.
It solves $\Delta\Psi=c\Psi$ weakly across the line, where
$c=\delta^{-2}\int_0^1\gamma'(\theta\Psi)\dd\theta$ is bounded.
The extension is locally $H^2$ and unique continuation
\cite{Aronszajn} gives $\Psi=0$. Conversely $\Psi=0$ forces $h=0$
by the maximum principle and decay.

Suppose now that the wave is even and nontrivial. Choose
$1-\max h<y_0<1$ and let $x_0>0$ be the last point at which the
line $y=y_0$ meets the surface. The ray $\{(x,y_0):x>x_0\}$ lies
in $\Om$ and
$\Psi(x_0,y_0)=\lim_{x\to+\infty}\Psi(x,y_0)=0$. Hence $\Psi$
cannot be strictly monotone along this ray, proving the assertion
since the vertical velocity is $\Psi_x$.
\end{proof}

\subsection{A first integral}
The following form of the flow force identity will be useful
in Section~\ref{sec:compact}. In particular, the term involving
the slope on the right of \eqref{eq:force} is nonpositive.
\begin{lemma}\label{lem:force}
For every solution of \eqref{eq:problem}, with $h=-\eta$, we have
\begin{equation}\label{eq:force}
 \int_{-1}^{1-h(x)}
 \left(\Psi_y^2-\Psi_x^2+2\delta^{-2}V(\Psi)\right)(x,y)\dd y
 =g h(x)^2+2\alpha^2\left(\frac1{\sqrt{1+h'(x)^2}}-1\right).
\end{equation}
\end{lemma}
\begin{proof}
Denote the left hand side by $I(x)$. Differentiating and substituting
$\delta^{-2}\gamma(\Psi)=\Psi_{xx}+\Psi_{yy}$, we obtain
\[
 I'(x)=2\int_{-1}^{1-h}\partial_y(\Psi_x\Psi_y)\dd y
            -h'(\Psi_y^2-\Psi_x^2)(x,1-h).
\]
On the bed $\Psi_x=0$ and on the surface $\Psi_x=h'\Psi_y$.
Consequently
\[
 I'=h'|\nabla\Psi(x,1-h)|^2
    =2ghh'-\frac{2\alpha^2h'h''}{(1+h'^2)^{3/2}} .
\]
This is the derivative of the right hand side of \eqref{eq:force}.
Both sides tend to zero at infinity.
\end{proof}

\subsection{Bounds in terms of the speed and surface displacement}
We next show that a bound on $\M$ controls the depth, the scale
parameter and the higher Sobolev norms of the solution, independently
of the horizontal extent of the wave.
\begin{lemma}\label{lem:physical}
For each $K<\infty$ there is a constant $C_K$ such that every
nontrivial solution with $\M\le K$ satisfies
\begin{equation}\label{eq:physical}
 \delta+\delta^{-1}+(\inf H)^{-1}+E+\|p\|_{H^5(S)}+\|\eta\|_{H^5(\R)}\le C_K .
\end{equation}
In fact for every integer $m\ge 1$ the corresponding $H^m$ norms
are bounded by $C_{K,m}$. Every individual solution is smooth up
to both boundaries.
\end{lemma}
\begin{proof}
We may take $K\ge1$. By Lemma~\ref{lem:depression} the depth
is at most 2. Integrating from the bed gives $\|\Psi\|_\infty\le2K$.
Multiplication of the interior equation by $\Psi$ and the Dirichlet
inequality on each vertical interval give
\begin{equation}\label{eq:delta-upper}
 \delta^2\int_{\Om}|\nabla\Psi|^2
 =-\int_{\Om}\Psi\gamma(\Psi)
 \le C(K)\int_{\Om}\Psi^2
 \le\frac{4C(K)}{\pi^2}\int_{\Om}|\nabla\Psi|^2 .
\end{equation}
We used $C(K)=\sup_{|q|\le2K}|\gamma(q)/q|$ with the quotient
continued at zero. The identity is justified by the weak equation
since $\Psi\in H_0^1(\Om)$ and $\gamma(\Psi)\in L^2$.
This bounds $\delta$ from above.

Fix $\epsilon_0>0$ so small that $\gamma(q)/q\ge1/2$ for
$|q|\le 2\epsilon_0$. By \eqref{eq:delta-upper},
$\|\Psi\|_\infty>2\epsilon_0$. There is a point $P_0$ where
$|\Psi(P_0)|=\epsilon_0$. Its distance from the boundary is at
least $\epsilon_0/K$, by integrating along a shortest segment.
On $B_\rho(P_0)$, $\rho=\epsilon_0/(2K)$, $\gamma(\Psi)$ has one
sign and $|\gamma(\Psi)|\ge\epsilon_0/4$. The divergence theorem gives
\[
 \frac{\epsilon_0\pi\rho^2}{4\delta^2}
 \le\left|\int_{\partial B_\rho(P_0)}\partial_\nu\Psi\right|
 \le 2\pi \rho K,
\]
which proves the lower bound on $\delta$.

For the depth estimate, let $d=\inf H$. By
Lemma~\ref{lem:depression} and the decay of $\eta$, this infimum
is attained at some $x_0$. There $h'=0$ and $|\Psi(x_0,y)|\le Kd$
throughout the vertical section.
Since $|V(q)|\le C_Kq^2$ for $|q|\le2K$, \eqref{eq:force} gives
\begin{equation}\label{eq:depth}
 g(2-d)^2
 \le d\left(K^2+C_K\delta^{-2}d^2\right)\le C_K' d .
\end{equation}
Thus $d\ge c_K>0$. So far only the speed bound has been used.

Next let $T=\eta'/\sqrt{1+\eta'^2}$. By \eqref{eq:problem},
$\|T'\|_\infty\le (2g+K^2/2)/\alpha^2$. Where $|\eta'|\ge1$,
\[
 \left|\frac{\dd}{\dd x}\log\sqrt{1+\eta'^2}\right|
   =|\eta'|\sqrt{1+\eta'^2}\,|T'|
   \le C_K|\eta'|^2 .
\]
Each component of $\{|\eta'|>1\}$ has finite endpoints since
$\eta'\to0$. Integrating from either endpoint gives
$\log\sqrt{1+\eta'^2}\le\log\sqrt2+C_K\|\eta'\|_2^2$ on the component.
The bound on $\M$ therefore controls $\|\eta'\|_\infty$.
In particular \eqref{eq:vertical} and its inverse have uniform
Lipschitz bounds.

We turn to the regularity estimates, beginning with local bounds.
The surface equation gives a bound on $\|\eta''\|_\infty$. Thus
both boundaries admit uniformly $C^{1,1}$ local representations
and their distance is at least $c_K$. Local
Dirichlet and interior $W^{2,q}$ estimates with a fixed $q>2$, applied
to $\Delta\Psi=\delta^{-2}\gamma(\Psi)$, give a uniform $C^{1,\beta}$
bound on smaller neighborhoods, $0<\beta<1-2/q$. Here and below
one may use the estimates in \cite{GT} after flattening on patches
of a fixed radius depending on $K$. The bound on $\nabla\Psi$ in
$C^{0,\beta}$ on the surface gives a $C^{2,\beta}$ bound for $\eta$.
The boundary Schauder estimate now gives a $C^{2,\beta}$ bound for
$\Psi$. In general, for $j\ge2$ a $C^{j,\beta}$ bound for $\Psi$ and $\eta$ gives
a $C^{j+1,\beta}$ bound for $\eta$ from the surface equation, and then
one of the same order for $\Psi$ by the Dirichlet estimate. For each
finite number of steps we use nested patches, starting with the same
radius at each horizontal location. This proves uniform local bounds
of all orders for $p$ and $\eta$.

To pass from these local bounds to global Sobolev estimates we
first need a uniform bound on the kinetic energy. We claim that
there exists $\epsilon_K>0$ such that
\begin{equation}\label{eq:core-detect}
 h(x)\le\epsilon_K\quad\Longrightarrow\quad
 \sup_{-1\le y\le 1-h(x)}|\Psi(x,y)|\le\epsilon_0 .
\end{equation}
If this failed, we could translate a sequence of waves so that
$h_n(0)\to0$ while $\sup_y|\Psi_n(0,y)|>\epsilon_0$. By the local
estimates, the lower bound on the depth and the bounds on $\delta$,
a subsequence converges in $C^2$ on compact sets in the fixed
coordinates. The limit solves \eqref{eq:problem} with $h_*\ge0$
and $h_*(0)=0$. The strong minimum principle applied to the surface
equation gives $h_*\equiv0$. Thus both $\Psi_*$ and its normal
derivative vanish on the upper edge. Extending by zero as in the
proof of Lemma~\ref{lem:depression} gives $\Psi_*\equiv0$, a
contradiction. Notice that this argument requires no decay of
the limiting solution.

In the region where $|\Psi|\le\epsilon_0$ we have
$\Psi\gamma(\Psi)\ge0$. It follows from the identity in
\eqref{eq:delta-upper}, \eqref{eq:core-detect} and the upper bound
on the depth that
\begin{equation}\label{eq:kinetic}
 \delta^2\int_{\Om}|\nabla\Psi|^2
    \le C_K\,|\{x:h(x)>\epsilon_K\}|
    \le C_K\epsilon_K^{-2}\|\eta\|_2^2 .
\end{equation}
Vertical Poincar\'e and the uniform bounds on the change of variables
now yield $\|p\|_{H^1(S)}\le C_K$. The surface part of $E$ is bounded
by $(g\|\eta\|_2^2+\alpha^2\|\eta'\|_2^2)/2$.

Regard the equation for $p$ as a homogeneous linear equation with
zeroth order coefficient $\delta^{-2}\int_0^1\gamma'(\theta p)\dd\theta$.
The preceding bounds apply to all its coefficients. For
$S_j=(j,j+1)\times(0,1)$ and $S_j^*=(j-1,j+2)\times(0,1)$ the local
Sobolev estimates up to a flat Dirichlet boundary give
\[
  \|p\|_{H^m(S_j)}\le C_{K,m}\|p\|_{L^2(S_j^*)},\qquad j\in\mathbb Z .
\]
Indeed one first uses the energy estimate with a horizontal cutoff
and then the higher order elliptic estimates on smaller sets
\cite[Chapter 6]{Evans}. There are no boundary terms at the vertical
ends of the larger rectangles since the cutoffs vanish there.
Squaring and summing gives the global estimates for $p$. Finally write
\[
 \eta''=\alpha^{-2}(1+\eta'^2)^{3/2}
  \left(g\eta+\frac{1+\eta'^2}{2H^2}p_z(\cdot,1)^2\right).
\]
All coefficient derivatives are uniformly bounded. The trace theorem
for $p_z$, the $L^2$ bound on $\eta$ and repeated differentiation of
this identity give the global estimates for $\eta$. A single solution
has finite $\M$ by Sobolev embedding and the positive depth. The zero
solution is smooth as well.
\end{proof}

\subsection{Recovery of the conformal variables}\label{sec:inverse}
We have seen how to recover a physical wave from a zero of $\F^c$.
To go in the opposite direction, we construct the inverse conformal
map and estimate its derivative in terms of $\M$.
\begin{proposition}\label{prop:conformal}
For every even solution of \eqref{eq:problem} in $\Oset$ there is a unique conformal
bijection $Z=X+iY:\Sigma\to\Om$ extending smoothly to the boundary,
taking the lower and upper edges to the bed and surface, respectively,
with $Z(-i)=-i$. It satisfies
\begin{equation}\label{eq:symmap}
 Z(-\overline\zeta)=-\overline{Z(\zeta)},\qquad
 \inf_{\overline\Sigma}\Re Z'>0,\qquad
 Z'(\xi+i\beta)\longrightarrow1\quad (|\xi|\to\infty)
\end{equation}
uniformly in $-1\le\beta\le1$. On a family with $\M\le K$ one has
\begin{equation}\label{eq:uniformmap}
 c_K\le\Re Z'\le |Z'|\le C_K\qquad\text{on }\overline\Sigma .
\end{equation}
\end{proposition}
\begin{proof}
We first construct the imaginary part of the inverse map. With
$z=(y+1)/H(x)$, let $\ell(x,y)=-z\eta(x)$, so $\ell\in H^1(\Om)$.
By the vertical Poincar\'e inequality and the Lax--Milgram theorem,
there is a unique $w$ with $w-\ell\in H^1_0(\Om)$ satisfying
$\int_{\Om}\nabla w\cdot\nabla\phi=0$ for all $\phi\in H^1_0(\Om)$.
Consequently $q=y+w$ is harmonic with boundary values $-1$ and $1$.
Local Dirichlet estimates give smoothness up to both boundaries and
\[
  |w|+|\nabla w|\longrightarrow0\qquad (|x|\to\infty).
\]
Indeed the local $L^2$ norm of $w$ tends to zero by integrability,
and the local Sobolev norms of its upper data $-\eta$ tend to zero
by Lemma~\ref{lem:physical}. Applying the estimates to $w-\ell$
on overlapping boundary patches proves the assertion.

The maximum principle gives $-1<q<1$ in the fluid. Hopf's lemma
and constancy of the boundary values give $q_y>0$ on both boundaries,
since the upper boundary is a graph. The harmonic function $q_y$
tends to one at either end. Applying the minimum principle on
truncations gives $\inf_{\overline\Om}q_y>0$. In particular each
level $q=\beta$, $-1\le\beta\le1$, is a graph over the entire line.
Choose the conjugate coordinate $\xi$ by
\[
  \xi_x=q_y,\qquad \xi_y=-q_x,\qquad \xi(0,-1)=0 .
\]
The domain is simply connected. Along each of these graphs
\[
 \frac{\dd\xi}{\dd x}=\frac{|\nabla q|^2}{q_y}\ge \inf q_y>0 .
\]
It follows that $\xi+iq$ is one-to-one and onto the strip, including
the boundary correspondence. Its inverse satisfies
$Z'=1/((q_y+iq_x)\circ Z)$. Uniqueness of $w$ and
the normalization of $\xi$ give the symmetry. The bounds on $q_y$
and $\nabla q$ imply $X_\xi=\Re Z'\ge c>0$. As $X(0,\beta)=0$,
we have $|X(\xi,\beta)|\ge c|\xi|$ uniformly in $\beta$. Now
$\nabla w\to0$ at the physical ends gives $Z'\to1$ in
\eqref{eq:symmap}.

For uniqueness, compose one such mapping with the inverse of
another to obtain an automorphism of $\Sigma$. Subtracting $\beta$
from its imaginary part gives a bounded harmonic function with
zero boundary data. To see that it vanishes, compare it on
$|\xi|<R$ with both signs of
$C\cos(\theta\beta)\cosh(\theta\xi)/\cosh(\theta R)$,
$0<\theta<\pi/2$, followed by $R\to\infty$. The real parts can
therefore differ only by a constant, fixed by the normalization.

It remains to establish \eqref{eq:uniformmap}. In view of $|q|\le1$
and Lemma~\ref{lem:physical}, the local boundary and interior
estimates yield uniform bounds on all derivatives of $q$ in fixed
coordinates. Suppose there were a sequence of waves with $q_y$
tending to zero at some sequence of points. Translating these
points to the section $x=0$ and using the lower bound on the depth,
we obtain by diagonal extraction a limiting graph and a harmonic
function with the same boundary values. In the limit $q_y\ge0$
with equality at some point of the closed fluid region. Hopf's
lemma excludes a boundary point. At an interior point the strong
minimum principle would give $q_y\equiv0$, contrary to the distinct
boundary values of $q$. Hence $q_y\ge c_K>0$, and the formula for
$Z'$ gives \eqref{eq:uniformmap}.
\end{proof}

\begin{corollary}\label{cor:equiv}
Equations \eqref{eq:Fc} in $\Oset_c$ and \eqref{eq:problem} in
$\Oset$ are equivalent in the even class. In a family of nontrivial
solutions with $\M\le K$, for each integer $k\ge1$,
\[
 \|\varphi\|_{H^k(\Sigma)}+\|\rho\|_{H^k(\R)}
     +\|Z'-1\|_{H^{k-1}(\Sigma)}\le C_{K,k}.
\]
\end{corollary}
\begin{proof}
Differentiating the identity for the inverse map and using
\eqref{eq:uniformmap} together with the estimates on the inverse
coordinates in Proposition~\ref{prop:conformal}, we obtain uniform
bounds on all derivatives of $Z$ of positive order. For an individual
wave the constants may depend on the wave. Applying the chain rule
to $\rho=\eta\circ X_+$ and $\varphi=\Psi\circ Z$, we obtain the
first two estimates from Lemma~\ref{lem:physical} and the lower
bounds on the Jacobians. Each
term contains a derivative of $\eta$ or $\Psi$, possibly of order
zero, estimated in $L^2$ after a change of variables. The harmonic
function $Y-\beta$ has traces $0$ and $\rho$ and is bounded. By
the strip uniqueness argument in the preceding proof it equals
$\mathcal H\rho$. Consequently \eqref{eq:DN} recovers the same
map and gives the last estimate. The change of variables leading to
\eqref{eq:Fc} is reversible. Uniqueness of the normalization proves
the correspondence, including the flat solution.
\end{proof}

Finally, we express the quantities in Theorem~\ref{thm:global}
in conformal coordinates. Setting $w_0(x)=1$ and $w_1(x)=1+|x|$,
we have for $j=0,1$
\begin{equation}\label{eq:confcontrol}
 \begin{aligned}
 \|v\|_\infty&=\left\|\frac{|\nabla\varphi|}{|Z'|}\right\|_{L^\infty(\Sigma)},\\
 \|\eta\|_{H^1}^2+j\mathcal I(\eta)
   &=\int_\R\left(w_j(X_+)\rho^2 A+\frac{\rho'^2}{A}\right)\dd\xi .
 \end{aligned}
\end{equation}
In particular, when $\M\le K$, the integral in \eqref{eq:confcontrol}
is comparable to $\|\rho\|_{H^1}^2+j\mathcal I(\rho)$ with constants
depending only on $K$ and the fixed data. This follows from
\eqref{eq:uniformmap} and $X_+(0)=0$, which give
$c_K|\xi|\le |X_+(\xi)|\le C_K|\xi|$. In particular, the moment
in \eqref{eq:single} detects separation equally well in the two
coordinate systems.

\section{The spike and its reflections}\label{sec:spike}
We return to the rescaled system \eqref{eq:scaled}. In order to
locate the center of the spike we shall need estimates for the
normal derivatives of the stream function on both components of
$\partial\SD$, as well as for their variation with the center.
For this purpose it is convenient to correct the boundary values
of $U_0$ by successive reflections. Throughout this section $D\ge3$.

\subsection{Uniform estimates on the dilated strip}
Covering $\SD$ by sets of fixed diameter and bounded overlap, we
see that the constants in the Sobolev embeddings, the $H^2$ product
estimates and the local trace inequalities can all be taken
independent of $D$. In particular, putting $I_+=(D-1,D)$ and
$I_-=(-D,-D+1)$, we have
\begin{equation}\label{eq:trace}
 \|u_t(\cdot,\pm D)\|_{H^{5/2}(\R)}
       \le C\|u\|_{H^4(\R\times I_\pm)} .
\end{equation}
We shall also use the following estimate for the conformal map
\begin{equation}\label{eq:colbound}
 \|\Gamma_D[r]'\|_{H^3(\SD)}
  +\sum_\pm\|\Gamma_D[r]'(\cdot,\pm D)\|_{H^3(\R)}
       \le C\|r\|_{H^4(\R)}.
\end{equation}
Indeed, the bounds on the two edges follow from
$|k|\coth(2D|k|)\le |k|+(2D)^{-1}$ and
$|k|/\sinh(2D|k|)\le(2D)^{-1}$, respectively. In the interior,
the contribution of the Fourier mode of frequency $k$ of $\mathcal H_Dr$ to
the Dirichlet integral is $|k|\coth(2D|k|)|\widehat r(k)|^2$.
Applying the same identity to the first three tangential derivatives
and using harmonicity gives \eqref{eq:colbound}. Integrating
$\Gamma_D[r]'$ from $-iD$ we further obtain
\[
 |\Gamma_D[r](X+it)|\le C(D+|X|)\|r\|_{H^4}.
\]
Consequently, on a sufficiently small ball in $H^4(\R)$ independent
of $D$, the $H^3$ norms of $j_r-1$ in the strip and on either edge
are bounded by $C\|r\|_{H^4}$. As $|T_r'|$ is bounded away from
zero there, the product estimates give uniform bounds on the first
two derivatives with respect to $r$ of these maps and of the
coefficients in the surface equation.

\subsection{The approximate solution}
Recall from \cite[Proposition 3.1]{EWZ} that the limit
\[
 c_U=\lim_{R\to\infty}R^{1/2}e^R U(R)
\]
exists and is nonzero. In fact, for each fixed $j\ge0$,
\begin{equation}\label{eq:tails}
 U^{(j)}(\rho)=(-1)^j(c_U+o(1))\rho^{-1/2}e^{-\rho}
       \quad\text{as }\rho\to\infty ,
\end{equation}
where $U^{(j)}$ denotes the $j$th radial derivative. Passing to
Cartesian coordinates, we find that for every multi-index $\beta$,
\begin{equation}\label{eq:cartdecay}
 |\partial^\beta U(P)|\le C_\beta(1+|P|)^{-1/2}e^{-|P|}.
\end{equation}
In particular, for each $k$ the translates of $U$ depend smoothly
on the center as elements of $H^k(\R^2)$.

Fix $|s|\le1$. Successive reflections of $(0,s)$ in the lines
$t=\pm D$ give the points $(0,d_j)$, where
$d_j=2jD+(-1)^js$, $j\in\mathbb Z$. Put
\begin{equation}\label{eq:Q}
 U_j(X,t)=U(X,t-d_j),\qquad
 Q_s=\sum_{j\in\mathbb Z}(-1)^j U_j,\qquad Z_s=\Ds Q_s .
\end{equation}
Here and below we suppress the dependence on $D$. In particular
$Z_s$ is the tangent to the family of approximate solutions and
is distinct from the conformal map $Z$. By \eqref{eq:cartdecay}
the series and any fixed number of its $s$ derivatives converge
in $H^k(\SD)$. On the upper edge the terms indexed by $j$ and
$1-j$ cancel in pairs, and on the lower edge the same is true of
$j$ and $-1-j$. Thus $Q_s,Z_s\in\Zcal_D^k$. Only the first
reflection in each edge enters the leading term of the normal
derivative there, as we make precise in Lemma~\ref{lem:images}.

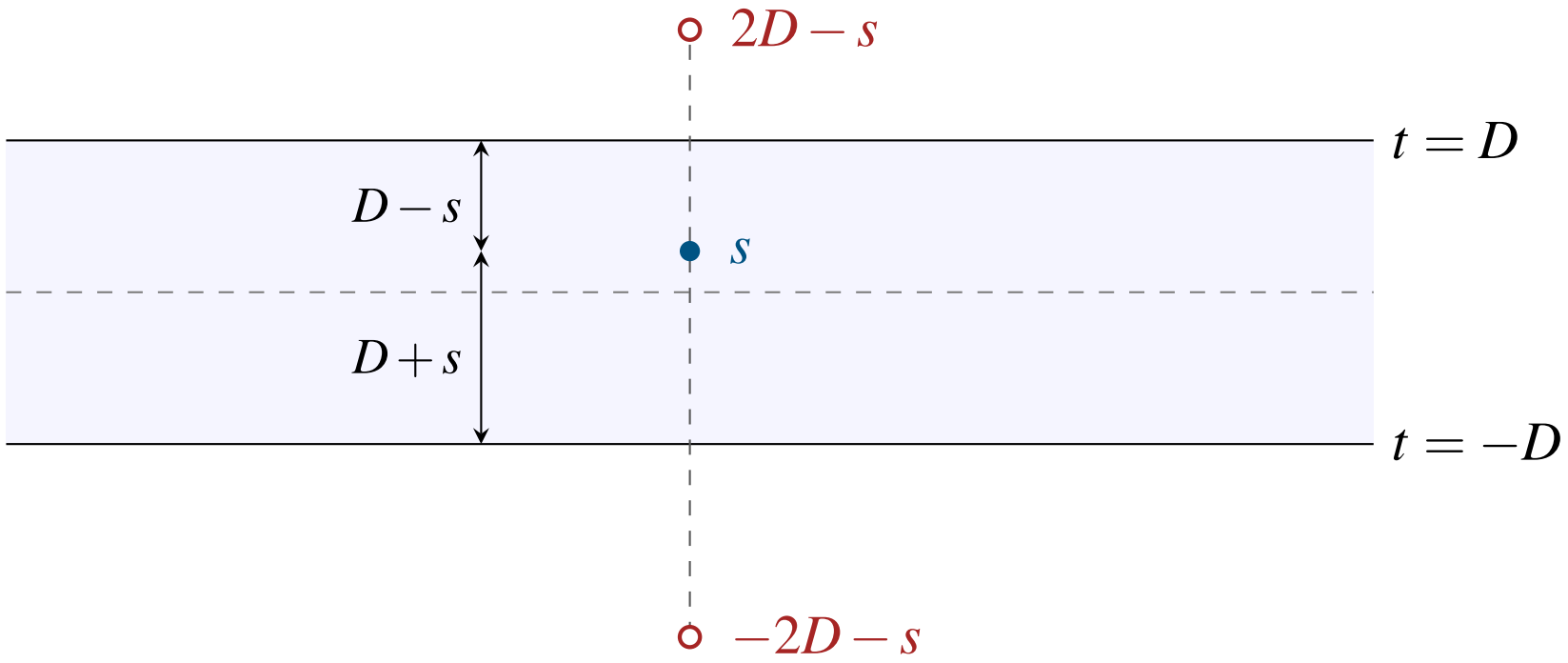
\begin{figure}[ht]
\centering
\begin{tikzpicture}[x=1cm,y=.68cm,>=stealth]
 \fill[blue!4] (-4.75,-1.55) rectangle (4.75,1.55);
 \draw[thin,dashed,black!50] (-4.75,0)--(4.75,0);
 \draw (-4.75,1.55)--(4.75,1.55) node[right] {$t=D$};
 \draw (-4.75,-1.55)--(4.75,-1.55) node[right] {$t=-D$};
 \draw[black!65,dashed] (0,-3.52)--(0,2.68);
 \fill[linkblue] (0,.42) circle (2pt) node[right=4pt] {$s$};
 \draw[headingred,thick,fill=white] (0,2.68) circle (2pt) node[right=4pt] {$2D-s$};
 \draw[headingred,thick,fill=white] (0,-3.52) circle (2pt) node[right=4pt] {$-2D-s$};
 \draw[<->] (-1.45,.42)--(-1.45,1.55) node[midway,left,yshift=-2.3pt] {\small $D-s$};
 \draw[<->] (-1.45,-1.55)--(-1.45,.42) node[midway,left,yshift=-2.2pt] {\small $D+s$};
\end{tikzpicture}
\caption{The spike and its nearest reflections in the dilated
conformal strip. The upper and lower distances to the center are
$D-s$ and $D+s$.}\label{fig:images}
\end{figure}

To pass from \eqref{eq:perturbed} to the ansatz $u=Q_s+v$, set
\[
 v=w+U_0-U_0^{\rm bc}-Q_s .
\]
The correction to $w$ has zero trace. In the notation of
\cite{EWZ}, $u$ is the rescaled stream function $\varphi$ and
the displacement of its center in the original strip is
$\tau=\delta s$. See Figure~\ref{fig:images}.

\begin{lemma}\label{lem:images}
Uniformly for $|s|\le1$ and all sufficiently large $D$ we have
\begin{align}
 \norm{\Ds^k(Q_s-U_0)}_{H^4(\SD)}
 +\sum_{\pm}\norm{\Ds^k Q_s}_{H^4(\R\times I_\pm)}
 &\le Ce^{-D},\quad 0\le k\le 2,\label{eq:qsize}\\
 \norm{\Ds^k(-\Delta Q_s+\gamma(Q_s))}_{H^2(\SD)}
 &\le CD e^{-2D},\quad 0\le k\le 1.\label{eq:qerr}
\end{align}
Moreover, for $k=0,1$,
\begin{equation}\label{eq:qtrace}
 \begin{aligned}
 \|\Ds^k\{(Q_s)_t(\cdot,D)-2U_y(\cdot,D-s)\}\|_{H^{5/2}}
      &\le Ce^{-3D},\\
 \|\Ds^k\{(Q_s)_t(\cdot,-D)+2U_y(\cdot,D+s)\}\|_{H^{5/2}}
      &\le Ce^{-3D}.
 \end{aligned}
\end{equation}
\end{lemma}
\begin{proof}
Suppose that a set lies at distance at least $L\ge1$ from
$(0,d_j)$. By \eqref{eq:cartdecay}, the squared $L^2$ norm on
this set of any of the derivatives of $U_j$ in question is at most
\[
 C\int_L^\infty \frac{\rho}{1+\rho}e^{-2\rho}\dd\rho\le Ce^{-2L}.
\]
For $j\ne0$ the distance from $(0,d_j)$ to $\SD$ is at least
$(2|j|-1)D-1$, while $(0,d_0)$ is at distance at least $D-2$
from either boundary layer. Summing gives \eqref{eq:qsize}.
For the upper layer we separate the terms $j=0,1$. The remaining
centers on either side have distances at least $3D-2+2kD$,
$k=0,1,\ldots$, from that layer. The oddness of $U_y$ in $y$ and
\eqref{eq:trace} now give the first estimate in \eqref{eq:qtrace}.
On the lower layer the corresponding pair is $j=0,-1$.

To prove \eqref{eq:qerr}, write $f(q)=\gamma(q)-q$. Since
$\Delta U_j=\gamma(U_j)$, the residual is
\[
  f(Q_s)-f(U_0)-\sum_{j\ne0}(-1)^j f(U_j).
\]
Set $R_j=|(X,t-d_j)|$ and $B=\sum_{j\ne0}e^{-R_j}$.
As $f(0)=f'(0)=0$, this expression and all its derivatives
occurring in \eqref{eq:qerr} are bounded in absolute value by
$C(e^{-R_0}B+B^2)$. Indeed, writing $w=Q_s-U_0$, we have
\[
 f(U_0+w)-f(U_0)=f'(U_0)w+
 w^2\int_0^1(1-\theta)f''(U_0+\theta w)\dd\theta .
\]
The derivatives of $w$ are bounded by $CB$ and those of $f'(U_0)$
by $Ce^{-R_0}$, including derivatives of order zero. Expanding
each $f(U_j)$, $j\ne0$, at zero gives the remaining bound.
On $|X|\le4D$ we use
$R_0+R_j\ge2|j|D-2$ and $R_j\ge(2|j|-1)D-1$ for $j\ne0$.
This gives a bound $Ce^{-2D}$ on a set of area $16D^2$.
On $|X|>4D$ we have $e^{-R_0}\le e^{-|X|}$ and
$B\le Ce^{-|X|/2}e^{-(D-1)/2}$ by the arithmetic bound
$R_j\ge(|X|+|t-d_j|)/2$. Integration proves the estimate.
This argument applies whether or not $\gamma$ is odd.
\end{proof}

\subsection{Uniform solvability in the transverse directions}
By (B), the only element of the kernel on the plane which is
even in $X$, up to a scalar factor, is the vertical derivative
of $U$. On the strip we impose orthogonality to $Z_s$ and allow
an error in this same direction. The resulting problem admits
an estimate uniform in the width of the strip.
\begin{lemma}\label{lem:border}
Let $L_s=-\Delta+\gamma'(Q_s)$ on $\SD$. For all sufficiently large
$D$ and $|s|\le1$ the operator
\begin{equation}\label{eq:border}
 \Bs(v,\lambda)=\big(L_s v-\lambda Z_s,\ \ip{v}{Z_s}_{L^2(\SD)}\big)
 :\Zcal_D^4\times\R\longrightarrow H^2_e(\SD)\times\R
\end{equation}
is an isomorphism and $\|\Bs^{-1}\|\le C$ independently of $D,s$.
\end{lemma}
\begin{proof}
First, the Dirichlet inverse of $-\Delta+1$ is uniformly bounded
from $H^2(\SD)$ to $H^4(\SD)$. Indeed, testing against the solution
bounds its $H^1$ norm by the $L^2$ norm of the data. We then sum
the squares of the local elliptic estimates as in
Lemma~\ref{lem:physical}, observing that a disk of radius one
meets at most one of the two flat boundaries. For fixed $D,s$,
$\gamma'(Q_s)-1$ and its first two derivatives decay at horizontal
infinity. Thus \eqref{eq:border} is a compact perturbation of
$(v,\lambda)\mapsto((-\Delta+1)v,\lambda)$ and has index zero.

It remains to prove a uniform lower bound. Otherwise, after
passing to a subsequence, we can find $D_n\to\infty$,
$s_n\to s_*\in[-1,1]$ and unit vectors $(v_n,\lambda_n)$ whose
images under \eqref{eq:border} tend to zero. Write $Z_n=Z_{s_n}$
and $Q_n=Q_{s_n}$, both taken on the strip of half-width $D_n$.
By \eqref{eq:qsize} and the $k=1$ estimate in \eqref{eq:qerr},
\[
 \|Z_n\|_2\longrightarrow\|U_y\|_{L^2(\R^2)}>0,\qquad
 \|L_{s_n}Z_n\|_2\le CD_ne^{-2D_n}.
\]
Taking the inner product of the first component of \eqref{eq:border}
with $Z_n$ and integrating by parts thus gives $\lambda_n\to0$,
since both traces vanish.

The zero extensions of $v_n$ are bounded in $H^1(\R^2)$. Taking
a subsequence we have weak convergence in this space and strong
local $H^3$ convergence on each fixed compact rectangle by the
original $H^4$ bounds. The limit $v$ satisfies
\[
 \big(-\Delta+\gamma'(U(\cdot,\cdot-s_*))\big)v=0,\qquad
 \ip{v}{U_y(\cdot,\cdot-s_*)}_{L^2(\R^2)}=0 .
\]
The orthogonality follows from strong $L^2$ convergence of the
zero extensions of $Z_n$ to $-U_y(\cdot,\cdot-s_*)$. The equation
implies $v\in H^2(\R^2)$, so (B) and evenness give $v=0$.
Given $\epsilon>0$, it follows from \eqref{eq:qsize} and
\eqref{eq:cartdecay} that, outside a sufficiently large fixed disk,
the $W^{2,\infty}$ norm of $\gamma'(Q_n)-1$ is at most $\epsilon$
for all large $n$. Inside the disk we have strong convergence of
$v_n$ to zero in $H^3$. Hence
$\|(\gamma'(Q_n)-1)v_n\|_{H^2}\to0$, whence
$(-\Delta+1)v_n\to0$ in $H^2$. The uniform Dirichlet estimate now
gives $\|v_n\|_{H^4}\to0$, a contradiction.
\end{proof}

\section{The equation for the center of the spike}\label{sec:reduction}
We now carry out the Lyapunov--Schmidt reduction of
\eqref{eq:scaled}. For each prescribed $s$ we first solve for
the surface and the correction to $Q_s$. We then use the
balance of the boundary integrals in \cite[Section 5]{EWZ}
to determine $s$. For the nondegeneracy argument in
Section~\ref{sec:regular} it will be important to estimate also
the derivative of this balance with respect to $s$.

\subsection{The augmented equations}
Write $u=Q_s+v$. As in Lemma~\ref{lem:border}, we introduce a
scalar $\lambda$ multiplying $Z_s$ in the interior equation.
For $w=(v,\lambda,r)$ set
\[
 \Wcal_D=\Zcal_D^4\times\R\times H^4_e(\R),\qquad
 \Y_D=H^2_e(\SD)\times\R\times H^2_e(\R),
\]
both equipped with the sum norm. Define $\Gs_D$ by
\begin{equation}\label{eq:aug}
 \Gs_D(s,w)=
 \left(
 \begin{array}{c}
 \Acal_D(Q_s+v,r)-\lambda Z_s\\[1mm]
 \ip{v}{Z_s}_{L^2(\SD)}\\[1mm]
 \Bcal_D(Q_s+v,r)
 \end{array}\right).
\end{equation}
For fixed $D$ this defines a map into $\Y_D$ on a neighborhood
of $[-1,1]\times\{0\}$ in $\R\times\Wcal_D$. It is continuously
differentiable in $s$ and smooth in $w$. In particular, the
orthogonality condition in the second component allows us to
work in the same spaces for all $s$.

\begin{lemma}\label{lem:aug}
For all sufficiently large $D$ and $|s|\le1$, the equation
$\Gs_D(s,w)=0$ has a unique solution $w_s=(v_s,\lambda_s,r_s)$
in the ball $\|w\|_{\Wcal_D}\le e^{-3D/2}$. Moreover,
$D_w\Gs_D(s,w_s)$ is invertible and $s\mapsto w_s$ is of
class $C^1$. Denoting differentiation in $s$ by a dot, we have
\begin{align}
 \|w_s\|_{\Wcal_D}+\|\dot w_s\|_{\Wcal_D}
     &\le CD^7 e^{-2D},\label{eq:wder}\\
 \|r_s\|_{H^4}+\|v_s\|_{H^4}+|\lambda_s|&\le CD^2e^{-2D}.
 \label{eq:wsize}
\end{align}
\end{lemma}
\begin{proof}
Let $K_s=D_w\Gs_D(s,0)$ and recall that
\[
  B_D=gD^{-3}-\alpha^2D^{-1}\partial_X^2 .
\]
From the symbol of $B_D$ we see that
$\|B_D^{-1}\|_{H^2\to H^4}\le CD^3$.
Grouping the unknowns as $(v,\lambda)$ and $r$, the first row
of blocks of $K_s$ is $(\Bs,E_s)$, where
\[
 E_s k=\big(2\Re\Gamma_D[k]'\,\gamma(Q_s),0\big).
\]
Although \eqref{eq:colbound} gives a uniform bound on $E_s$,
we have no corresponding smallness estimate. We therefore take as
our principal part the triangular operator
\[
 \begin{pmatrix}\Bs&E_s\\0&B_D\end{pmatrix}.
\]
By Lemma~\ref{lem:border}, its inverse has norm at most $CD^3$.
The two terms omitted from the last row of $K_s$ are
$(Q_s)_t(\cdot,D)v_t(\cdot,D)$ and
$-(Q_s)_t(\cdot,D)^2\mathcal N_D k$. Their operator norms are
$O(e^{-D})$ and $O(e^{-2D})$, respectively, by
\eqref{eq:trace}--\eqref{eq:colbound} and \eqref{eq:qsize}.
The Neumann series gives
\begin{equation}\label{eq:ainv}
 \|K_s^{-1}\|_{\Y_D\to\Wcal_D}\le CD^3 .
\end{equation}

Next, on a small ball in $\Wcal_D$ of fixed radius,
$D_w^2\Gs_D$ and $\partial_sD_w\Gs_D$ are bounded uniformly in
$D$ and $s$. Indeed, the coefficients and their first two
variations satisfy the bounds following \eqref{eq:colbound},
while $Q_s,Z_s,\Ds Z_s$ are uniformly bounded in $H^4$ by
\eqref{eq:qsize}. The assertion follows from the product and
trace estimates of Section~\ref{sec:spike}, as the derivatives
of $\gamma$ need only be bounded on a fixed compact interval.
Also, by \eqref{eq:qerr} and \eqref{eq:qtrace},
\begin{equation}\label{eq:augres}
 \|\Gs_D(s,0)\|_{\Y_D}+\|\partial_s\Gs_D(s,0)\|_{\Y_D}
          \le CD e^{-2D}.
\end{equation}
For the last component this uses the $H^2$ product estimate
on the boundary, applied also after differentiation in $s$.

It follows that the map $w\mapsto w-K_s^{-1}\Gs_D(s,w)$ takes
the ball of radius $e^{-3D/2}$ into itself and is a contraction
there for large $D$. Indeed, its value at zero is bounded by
$CD^4e^{-2D}$, less than half the radius, and its Lipschitz
constant is at most $CD^3e^{-3D/2}<1/2$. Its unique fixed point
satisfies $\|w_s\|\le CD^4e^{-2D}$. By \eqref{eq:ainv} we also have
$\|D_w\Gs_D(s,w_s)^{-1}\|\le CD^3$. Thus the implicit function
theorem gives
\[
 \dot w_s=-D_w\Gs_D(s,w_s)^{-1}\partial_s\Gs_D(s,w_s).
\]
The last factor has norm at most $CD e^{-2D}+C\|w_s\|$, which
proves \eqref{eq:wder}.

To improve the estimate on $w_s$, write the surface equation
as $B_Dr_s=-f_s+R_s$, where
\[
 f_s=\frac{(Q_s+v_s)_t(\cdot,D)^2}{2j_{r_s}^+},\qquad
 R_s=\frac{\alpha^2}{D}
 \left(\frac{a_{r_s}r_s''-r_s'\mathcal N_Dr_s'}{(j_{r_s}^+)^{3/2}}
                 -r_s''\right).
\]
We have
\[
 \|R_s\|_{H^2}\le CD^{-1}\|r_s\|_{H^4}^2,\qquad
 \|f_s\|_{H^2}\le Ce^{-2D},\qquad
 \|f_s\|_1\le CD^{-1/2}e^{-2D}.
\]
For the last estimate combine \eqref{eq:qtrace} and the preliminary
bound on $v_s$ with $\|U_y(\cdot,D-s)\|_2\le CD^{-1/4}e^{-D}$,
which follows from \eqref{eq:cartdecay} by the change of variables
used below in \eqref{eq:Iasym}. The symbol $D^3/(g+\alpha^2D^2k^2)$
of $B_D^{-1}$ has $L^2$ norm at most $CD^{5/2}$ on $|k|\le1$
and is bounded by $CD/(1+k^2)$ on $|k|\ge1$. Hence
\[
 \|B_D^{-1} f_s\|_{H^4}\le C(D^{5/2}\|f_s\|_1+D\|f_s\|_{H^2})
       \le CD^2e^{-2D}.
\]
As $\|B_D^{-1}R_s\|_{H^4}\le CD^2\|r_s\|_{H^4}^2$, the preliminary
estimate allows us to absorb this term, giving
$\|r_s\|_{H^4}\le CD^2e^{-2D}$. Applying Lemma~\ref{lem:border}
to the first two equations in \eqref{eq:aug} now yields
\[
 \|v_s\|_{H^4}+|\lambda_s|\le C\left(De^{-2D}+
       \|v_s\|_{H^4}^2+\|r_s\|_{H^4}\right).
\]
Here the last term bounds $(j_{r_s}-1)\gamma(Q_s+v_s)$ in $H^2$.
This proves \eqref{eq:wsize}.
\end{proof}

\subsection{A balance on the two boundaries}
It remains to choose $s$ so that $\lambda_s=0$. To this end,
put $u_s=Q_s+v_s$, $T=T_{r_s}$ and pass to the rescaled physical
coordinates $(x',Y)$ in $\Omega_s^D=T(\SD)$. The function
$\psi_s=u_s\circ T^{-1}$ satisfies
\[
 -\Delta\psi_s+\gamma(\psi_s)
       =\lambda_s\left(\frac{Z_s}{|T'|^2}\right)\circ T^{-1}.
\]
Multiplying by $\partial_Y\psi_s$ and changing variables back
to $\SD$ cancels the denominator on the right. Accordingly, set
\begin{equation}\label{eq:J}
 \Jd(s)=\int_{\SD} Z_s\,
  \frac{\Im T'\,\partial_Xu_s+\Re T'\,\partial_tu_s}{|T'|^2}
       \dd X\dd t,\qquad F_D(s)=\lambda_s\Jd(s).
\end{equation}
The quotient is $(\partial_Y\psi_s)\circ T$. By \eqref{eq:colbound},
\eqref{eq:qsize} and \eqref{eq:wsize}, $T'=1+O(D^2e^{-2D})$
uniformly and $Z_s=-\partial_t U_0+O(e^{-D})$ in $L^2$. Hence
\begin{equation}\label{eq:Jlimit}
 \Jd(s)=-\|U_y\|_{L^2(\R^2)}^2+o(1)
\end{equation}
uniformly in $|s|\le1$. Thus for $D$ large the remaining scalar
equation is equivalent to $F_D(s)=0$.

The advantage of this formulation is that $F_D$ can be computed
entirely from boundary values. Indeed, integrating by parts in
the equation for $\psi_s$ tested against $\partial_Y\psi_s$ gives
\[
 F_D(s)=-\frac12\int_{\partial\Omega_s^D}
                        |\nabla\psi_s|^2\nu_Y\dd S .
\]
Here we used $\nabla\psi_s=(\partial_\nu\psi_s)\nu$ on the
boundary and the fact that the integral of $\partial_YV(\psi_s)$
vanishes. These integrations by parts are justified by first
inserting a horizontal cutoff and then using the integrability
of $|\nabla\psi_s|^2+|V(\psi_s)|$ to remove it.
On either boundary $|\nabla\psi_s|^2\circ T=(\partial_t u_s)^2/|T'|^2$
and $\nu_Y\dd S=\pm\Re T'\dd X$. Thus, with
$b_\pm(X,s)=\Re T'(X,\pm D)/|T'(X,\pm D)|^2$,
\begin{equation}\label{eq:balance}
 F_D(s)=-\frac12\int_\R\left\{
 b_+(\partial_t u_s(X,D))^2-b_-(\partial_t u_s(X,-D))^2
 \right\}\dd X .
\end{equation}

\begin{lemma}\label{lem:der}
Put $I(R)=\int_{\R}U_y(X,R)^2\dd X$, $R>0$. Uniformly for
$|s|\le1$ we have
\begin{equation}\label{eq:balanceC1}
 F_D(s)=-2\{I(D-s)-I(D+s)\}+\Rd(s),\qquad
 \|\Rd\|_{C^1([-1,1])}\le CD^7e^{-3D}.
\end{equation}
Moreover
\begin{equation}\label{eq:derleading}
 F_D'(s)=-8\sqrt{\pi}\,c_U^2 D^{-1/2}e^{-2D}
                      \big(\cosh(2s)+o(1)\big) .
\end{equation}
\end{lemma}
\begin{proof}
Write $A_\pm(s)=\partial_t u_s(\cdot,\pm D)$ and
$P_\pm(s)=\pm 2U_y(\cdot,D\mp s)$. By \eqref{eq:qtrace} and
\eqref{eq:wder},
\[
 \|A_\pm-P_\pm\|_{C^1_s L^2_X}\le CD^7 e^{-2D},\qquad
 \|P_\pm\|_{C^1_s L^2_X}\le Ce^{-D}.
\]
We write $C^1_s L^2_X$ for $C^1([-1,1],L^2(\R))$ and use the
same convention for the other norms below. The second bound
also follows by applying the trace estimate to a translate of
$U$ on a strip of width one.
By Cauchy--Schwarz and the product rule,
\[
 \|A_\pm^2-P_\pm^2\|_{C^1_s L^1_X}
 \le C\|A_\pm-P_\pm\|_{C^1_s L^2_X}
        \|A_\pm+P_\pm\|_{C^1_s L^2_X}.
\]
By \eqref{eq:colbound} and \eqref{eq:wder},
$\|b_\pm-1\|_{C^1_s L^\infty_X}\le CD^7e^{-2D}$. Thus replacing
$b_\pm$ by $1$ in \eqref{eq:balance} costs at most $CD^7e^{-4D}$
in $C^1([-1,1])$, while replacing $A_\pm$ by $P_\pm$ costs at
most $CD^7e^{-3D}$. This proves \eqref{eq:balanceC1}, including
the estimate on $\Rd'$ furnished by the differentiated equations.

For the asymptotics of $I$ we have
\begin{equation}\label{eq:Iasym}
 I(R)=(\sqrt\pi\,c_U^2+o(1))R^{-1/2}e^{-2R},\qquad
 I'(R)=(-2\sqrt\pi\,c_U^2+o(1))R^{-1/2}e^{-2R}.
\end{equation}
To prove both formulas let $\rho=(X^2+R^2)^{1/2}$. We have
\[
 U_y(X,R)=\frac R\rho U'(\rho),\qquad
 U_{yy}(X,R)=\frac{R^2}{\rho^2}U''(\rho)
                 +\frac{X^2}{\rho^3}U'(\rho).
\]
Differentiate under the integral to get $I'=2\int U_yU_{yy}$.
Set $X=\sqrt R\,q$ in each integral. For $R\ge1$,
\[
 \rho-R=\frac{q^2}{\sqrt{1+q^2/R}+1}\ge\sqrt{1+q^2}-1,
 \qquad \rho-R\longrightarrow q^2/2.
\]
After multiplication of the integrals by $\sqrt R\,e^{2R}$ the
integrands are dominated by $C\exp(-2(\sqrt{1+q^2}-1))$.
By \eqref{eq:tails} they converge to $c_U^2e^{-q^2}$ and
$-2c_U^2e^{-q^2}$, respectively. This proves \eqref{eq:Iasym}.
Now differentiate \eqref{eq:balanceC1}. The main term is
$2(I'(D-s)+I'(D+s))$. Substitution of \eqref{eq:Iasym} proves
\eqref{eq:derleading}, since $D^7e^{-3D}=o(D^{-1/2}e^{-2D})$.
\end{proof}

\subsection{The displacement of the center}
It follows from Lemma~\ref{lem:der} that $F_D$ has a unique
simple zero near the origin. To locate it more precisely we
compare the solution for $s=0$ with the corresponding solution
in a strip with both boundaries fixed. The latter problem is
invariant under reflection in the midline.

\begin{lemma}\label{lem:center}
For $D$ sufficiently large,
\begin{equation}\label{eq:Fzero}
 |F_D(0)|\le CD^3 e^{-4D}.
\end{equation}
\end{lemma}
\begin{proof}
Set $s=0$, fix $r=0$ and solve only the first two equations
of \eqref{eq:aug}. The contraction argument in Lemma~\ref{lem:aug}
now uses just the inverse of $\mathcal T_0$ in \eqref{eq:border}.
It gives a unique solution $(v^0,\lambda^0)$ in the ball of
radius $e^{-3D/2}$, with
$\|v^0\|_{H^4}+|\lambda^0|\le CD e^{-2D}$.
Since $Q_0$ is even and $Z_0$ is odd in $t$, the pair
$(v^0(X,-t),-\lambda^0)$ solves the same problem.
Uniqueness implies that $v^0$ is even in $t$ and $\lambda^0=0$.

Put $u^0=Q_0+v^0$, $u_0=Q_0+v_0$ and $d=u_0-u^0$.
Using $\|d\|_{H^4}\le CD^2e^{-2D}$ directly in \eqref{eq:balance}
would lose a factor $e^{-D}$ in \eqref{eq:Fzero}. To recover it
we estimate $d_t$ on the two edges. Subtracting the interior
equations gives
\[
 (1-\Delta)d=f,\quad d|_{t=\pm D}=0,\qquad
 f=\lambda_0Z_0+(1-j_{r_0})\gamma(u_0)
       +\left(1-\int_0^1\gamma'(u^0+\theta d)\dd\theta\right)d .
\]
For $|t|\le D$, \eqref{eq:cartdecay} and summation of the reflections
give
\[
 \|Q_0(\cdot,t)\|_2+\|Z_0(\cdot,t)\|_2\le Ce^{-|t|}.
\]
Indeed a slice of a translate at vertical distance $L$ is bounded
in $L^2$ by $Ce^{-L}$ by the trace estimate on a unit layer and
integration of \eqref{eq:cartdecay} outside radius $(L-1)_+$.
The same slice bounds hold for $u^0,u_0$, since the errors
are $O(D^2e^{-2D})$ in $H^4$. By $\gamma'(0)=1$,
$\|d\|_\infty\le CD^2e^{-2D}$ and \eqref{eq:colbound}, we obtain
\[
 \|f(\cdot,t)\|_2\le CD^2e^{-2D}e^{-|t|}.
\]
Taking the Fourier transform in $X$ and using the Dirichlet Green
function on $(-D,D)$, we find
\[
 \widehat{d_t}(k,\pm D)=\mp\int_{-D}^D
  \frac{\sinh(\langle k\rangle(D\pm t))}
       {\sinh(2D\langle k\rangle)}\,\widehat f(k,t)\dd t .
\]
The multipliers are bounded by $Ce^{-(D\mp t)}$. Consequently
\begin{equation}\label{eq:edgegain}
 \|d_t(\cdot,\pm D)\|_2
 \le CD^2e^{-2D}\int_{-D}^D e^{-(D\mp t)-|t|}\dd t
 \le CD^3e^{-3D}.
\end{equation}
By symmetry, the integrals of the squared normal derivatives
of $u^0$ on the two edges agree. Subtracting their difference
from \eqref{eq:balance} at $s=0$, and using
$\|b_\pm(\cdot,0)-1\|_\infty\le CD^2e^{-2D}$, we conclude that
\[
 |F_D(0)|\le Ce^{-D}\sum_\pm\|d_t(\cdot,\pm D)\|_2
                  +CD^2e^{-4D}\le CD^3e^{-4D}.
\]
\end{proof}

\begin{proposition}\label{prop:root}
For all sufficiently large $D$, there is precisely one solution of
\eqref{eq:scaled} of the form
\begin{equation}\label{eq:tube}
 u=Q_s+v,\quad |s|\le1,\qquad
 \ip{v}{Z_s}_{L^2(\SD)}=0,\qquad
 \|v\|_{H^4(\SD)}+\|r\|_{H^4(\R)}\le e^{-3D/2},
\end{equation}
with $v\in\Zcal_D^4$, $r\in H^4_e(\R)$. Its center $s=s_D$ satisfies
\begin{equation}\label{eq:sbound}
 |s_D|\le CD^{7/2}e^{-2D},\qquad
 \left.\frac{\mathrm d\lambda_s}{\mathrm d s}\right|_{s=s_D}
 =\left(\frac{8\sqrt\pi\,c_U^2}{\|U_y\|_{L^2(\R^2)}^2}+o(1)\right)
                 D^{-1/2}e^{-2D}.
\end{equation}
\end{proposition}
\begin{proof}
By \eqref{eq:derleading}, $-F_D'(s)\ge c D^{-1/2}e^{-2D}$
throughout $[-1,1]$. Together with \eqref{eq:Fzero} this gives
$F_D(-1)>0>F_D(1)$. The unique zero $s_D$ satisfies the first
bound in \eqref{eq:sbound} by the mean value theorem. At $s_D$,
\eqref{eq:J} gives $\dot\lambda_s=F_D'(s)/\Jd(s)$, so the second
assertion follows from \eqref{eq:Jlimit} and \eqref{eq:derleading}.

Any solution in \eqref{eq:tube} solves \eqref{eq:aug} with
$\lambda=0$. By Lemma~\ref{lem:aug} it must therefore coincide
with the solution constructed at $s=s_D$. Conversely,
\eqref{eq:wsize} places this solution in \eqref{eq:tube}.
\end{proof}

\section{Nondegeneracy of the small waves}\label{sec:regular}

The simple zero of $\lambda_s$ found in
Proposition~\ref{prop:root} fixes the vertical position of the
spike. We will show that horizontal translation accounts for the
entire kernel of the coupled linearization.

\subsection{The kernel in rescaled coordinates}
Fix $D$ sufficiently large. Unless otherwise indicated, all
quantities in this subsection are evaluated at $s=s_D$. With
$(u,r)=(Q_s+v_s,r_s)$, let
\[
 \mathcal P=D_{(u,r)}(\Acal_D,\Bcal_D)(u,r).
\]
The first component of a variation has zero trace on
$\partial\SD$. Since $(u,r)$ is even in $X$, the operator
$\mathcal P$ preserves the even and odd subspaces.

\begin{proposition}\label{prop:kernel}
On the even subspace $\ker\mathcal P=\{0\}$. On
$(H^4(\SD)\cap H_0^1(\SD))\times H^4(\R)$ we have
\[
 \ker\mathcal P=\spn\{(u_X,r')\}.
\]
\end{proposition}
\begin{proof}
Let $(\phi,k)$ be an even element of the kernel. For fixed $u$, the derivative of the phase condition is
\[
 \frac{\dd}{\dd s}\ip{u-Q_s}{Z_s}
       =-\|Z_s\|_2^2+\ip{v_s}{\Ds Z_s}.
\]
It is bounded away from zero by \eqref{eq:qsize} and
\eqref{eq:wsize}. There is thus a unique $\sigma$ such that
\begin{equation}\label{eq:phasevar}
 \ip{\phi-\sigma Z_s}{Z_s}+
       \sigma\ip{v_s}{\Ds Z_s}=0 .
\end{equation}
Taking $\dot v=\phi-\sigma Z_s$ and using $\mathcal P(\phi,k)=0$,
we obtain
\[
 D_w\Gs_D(s,w_s)(\dot v,0,k)+\sigma\partial_s\Gs_D(s,w_s)=0 .
\]
Indeed, the variation of $Q_s+v_s$ is $\phi$ and the second
equation is precisely \eqref{eq:phasevar}. The term involving
$\Ds Z_s$ in the first equation vanishes since $\lambda_s=0$.
Differentiating $\Gs_D(s,w_s)=0$ and applying
Lemma~\ref{lem:aug}, we conclude that
\[
 (\dot v,0,k)=\sigma\Ds w_s,\qquad \sigma\dot\lambda_s=0 .
\]
By \eqref{eq:sbound}, $\dot\lambda_s\ne0$. Thus $\sigma=0$ and
$(\phi,k)=(0,0)$.

On the odd subspace the relevant approximate kernel element is
$Z^o=\partial_X Q_s$. We claim that the operator
\begin{equation}\label{eq:oddborder}
 (\phi,\mu,k)\longmapsto
 \big(\mathcal P_1(\phi,k)-\mu Z^o,\,
           \ip{\phi}{Z^o},\,\mathcal P_2(\phi,k)\big)
\end{equation}
is invertible on odd functions, with $\mu\in\R$. To see this,
first linearize at $(Q_s,0)$. The upper block satisfies the estimate
of Lemma~\ref{lem:border} with $Z^o$ in place of $Z_s$. Indeed,
$Z^o$ has zero trace and
\[
 \|L_s Z^o\|_{H^2}
 =\|\partial_X(-\Delta Q_s+\gamma(Q_s))\|_{H^2}
 \le CD e^{-2D}.
\]
The last inequality follows by taking one more horizontal derivative
of the product expansion in the proof of Lemma~\ref{lem:images},
using \eqref{eq:cartdecay} through order five. In the contradiction argument
the limiting kernel element is odd in $X$ and orthogonal to
$U_x(\cdot,\cdot-s_*)$. By {\rm(B)} it must vanish, as $U_y$ is
even in $X$. The rest of the argument is unchanged. Combining the
estimate for the upper block with the bounds for the surface and
coupling terms in \eqref{eq:ainv}, we obtain an inverse of norm
at most $CD^3$. By Lemma~\ref{lem:aug}, changing the point of
linearization from $(Q_s,0)$ to $(u,r)$ changes the operator by at
most $C(\|v_s\|_{H^4}+\|r_s\|_{H^4})$ in norm. In view of
\eqref{eq:wsize}, this is $o(D^{-3})$, proving the claim.

The physical solution associated with $(u,r)$ is smooth by
Lemma~\ref{lem:physical}, and Corollary~\ref{cor:equiv} gives finite
Sobolev norms of all orders in conformal coordinates at fixed $D$.
Differentiation with respect to horizontal translation is therefore
legitimate and gives $\mathcal P(u_X,r')=0$. Moreover
$\ip{u_X}{Z^o}=\|U_x\|_{L^2(\R^2)}^2+o(1)\ne0$.
Subtracting a suitable multiple of $(u_X,r')$ from any odd kernel
element gives one whose first component is orthogonal to $Z^o$.
By \eqref{eq:oddborder} with $\mu=0$ that difference vanishes.
\end{proof}

\subsection{Nondegeneracy in the original variables}
Write $(\varphi_\delta,\rho_\delta)$ for the solution obtained
from Proposition~\ref{prop:root} by undoing the rescaling in
\eqref{eq:coord}. The following is the result we shall use to
initiate the global continuation.

\begin{proposition}[Nondegeneracy of the small waves]\label{prop:local}
Under {\rm(A)} and {\rm(B)} there exists $\delta_0>0$ such that,
for each $0<\delta<\delta_0$, the linearized operator
\[
 D_{(\varphi,\rho)}\F^c(\varphi_\delta,\rho_\delta,\delta)
       \colon\X_c\longrightarrow\Y_c
\]
is an isomorphism. Without the restriction to even functions its
kernel is
$\spn\{(\partial_\xi\varphi_\delta,\rho_\delta')\}$.
Moreover,
\[
 \Cwave_{\rm loc}
   =\{(\varphi_\delta,\rho_\delta,\delta):0<\delta<\delta_0\}
\]
is a locally unique real analytic graph in the even spaces.
For fixed $\delta$ it contains the unique solution in the class
specified by \eqref{eq:tube}.
\end{proposition}
\begin{proof}
We first establish surjectivity in the even spaces at the scale
of the spike. Given even data $(f,h)$, use Lemma~\ref{lem:aug}
to solve
\[
 D_w\Gs_D(s,w_s)(d,\mu,k)=(f,0,h).
\]
The scalar component $\mu$ need not vanish. Since
$\dot\lambda_s\ne0$ at $s=s_D$, we can eliminate it by varying
the center. More precisely, set
\[
 \sigma=-\frac{\mu}{\dot\lambda_s},\qquad
 \widetilde w=(d,\mu,k)+\sigma\partial_s w_s .
\]
Then $\widetilde w_2=0$, and differentiation of
$\Gs_D(s,w_s)=0$ gives
\[
 D_w\Gs_D(s,w_s)\widetilde w+\sigma\partial_s\Gs_D(s,w_s)
       =(f,0,h).
\]
Reading off the first and third equations at $\lambda_s=0$, we
obtain
\[
 \mathcal P(\widetilde w_1+\sigma Z_s,\widetilde w_3)=(f,h).
\]
This proves surjectivity. Proposition~\ref{prop:kernel} and the
bounded inverse theorem now give the desired isomorphism on the
dilated strip.

For fixed $\delta>0$, \eqref{eq:coord} defines a bounded linear
isomorphism of the spaces of unknowns. The corresponding map on
the residuals is given by
\[
 \delta^2\F^c_1(\varphi,\rho,\delta)(\delta X,\delta t),\qquad
 \delta^2\F^c_2(\varphi,\rho,\delta)(\delta X),
\]
and is likewise an isomorphism. Differentiation at fixed $\delta$
therefore gives the assertion on $\X_c$. Under this change of
variables the generator of the kernel in
Proposition~\ref{prop:kernel} becomes a nonzero multiple of
$(\partial_\xi\varphi_\delta,\rho_\delta')$.

Indeed, \eqref{eq:Fc} involves only derivatives of the holomorphic
correction and hence commutes with shifts of the strip. The
normalized map after a shift $h$ is $Z_h(\zeta)=Z(\zeta+h)-X(h,-1)$.
This translates the physical wave to the left by $X(h,-1)$, with
$X_\xi(0,-1)>0$.

Finally, fix $D_0$ sufficiently large. By Lemma~\ref{lem:analytic}
and the invertibility just proved, the analytic implicit function
theorem gives a unique local graph of even solutions through the
wave at $\delta=D_0^{-1}$. Under \eqref{eq:coord} the
solutions on this graph depend continuously on $D$ in $H^4$, after
identifying $\SD$ with $\Sigma_{D_0}$ by the linear change
$t=(D/D_0)t_0$. Indeed dilations act strongly continuously at
positive scales, first on functions smooth up to the two edges with
compact horizontal support, and then by density and local uniform
boundedness. The series defining
$Q_s,Z_s$ are also continuous there by \eqref{eq:cartdecay} and
locally uniform summability after identification.

The equation $\ip{u-Q_s}{Z_s}=0$ has a continuous choice of root
near $s_{D_0}$, by the nonvanishing phase derivative and continuity
of this derivative in the parameters. The strict inequalities in
\eqref{eq:tube} hold at the constructed solution for $D_0$ sufficiently
large. They persist on a neighborhood of it. Proposition~\ref{prop:root}
therefore identifies the implicit graph there with our constructed
solutions. This proves real analyticity on the entire small interval.
\end{proof}

\subsection{Identification of the small waves}
To identify the waves of \cite{EWZ} it suffices to place them
in the neighborhood \eqref{eq:tube}.

\begin{lemma}\label{lem:identification}
For the same choice of $U$ and $k_0\ge4$, the waves of
\cite[Theorem 1.1]{EWZ} belong to $\Cwave_{\rm loc}$ for all
sufficiently small $\delta$.
\end{lemma}
\begin{proof}
Consider an even wave satisfying \cite[(1.12)--(1.13)]{EWZ}
and the bound on $\tau$ therein. With $s_0=\tau/\delta$ we have
$s_0=o(1)$. We claim that, for some fixed $N$,
\begin{equation}\label{eq:oldneighborhood}
 \|r\|_{H^4}+\|u-Q_{s_0}\|_{H^4(\SD)}\le CD^N e^{-2D}.
\end{equation}

We first estimate the boundary correspondence on the original
scale. Put $\varepsilon=\|\eta\|_{H^4}\le CD^{k_0-1}e^{-2D}$. The
imaginary part $q$ of $Z^{-1}$ satisfies
\[
 \|q-y\|_{C^{3,\theta}(\overline{\Om})}\le C_\theta\varepsilon,
 \qquad 0<\theta<1/2.
\]
Indeed $q-y$ has boundary values $0$ and $-\eta$. The maximum
principle and local Schauder estimates give the assertion since
$\|\eta\|_{C^{3,\theta}}\le C_\theta\varepsilon$ and the depth
is bounded below by one. By the Cauchy--Riemann equations,
$(X_+^{-1})'=(q_y-\eta' q_x)|_{y=1+\eta(x)}$. Thus
$\|X_+'-1\|_{W^{2,\infty}}\le C\varepsilon$, and a change of variables
gives
\[
 \|\rho\|_{L^2}+\|\eta'\circ X_+\|_{H^3}\le C\varepsilon .
\]
Write $\mathcal N=\mathcal T\partial_\xi+R$, where $\mathcal T$
is the Hilbert transform and $R$ has symbol
$|k|(\coth(2|k|)-1)$. In particular $R$ maps $L^2$ into $H^3$.
Putting $a_0=\eta'\circ X_+$, we have
\[
 (I-a_0\mathcal T)\rho'=a_0(1+R\rho).
\]
The Neumann series converges both on $L^2$, where $\rho'=a_0X_+'$
is already known to lie, and on $H^3$. Thus
$\|\rho\|_{H^4}\le C\varepsilon$ and, after dilation,
$\|r\|_{H^4}\le CD^{3/2}\varepsilon$.

By radial symmetry, the three terms approximating $\Psi$ in
\cite[(1.12)]{EWZ} give $P=U_0-U_1-U_{-1}$ at $s=s_0$ in the
dilated coordinates. Thus
\[
 \|\Psi(\delta\,\cdot)-P\|_{H^4(\delta^{-1}\Om)}
 \le CD^N e^{-2D}.
\]
Put $G=\Gamma_D[r]$ and $T_{\lambda r}=\mathrm{Id}+\lambda G$,
$0\le\lambda\le1$. Since $\|\nabla G\|_{H^3}\le C\|r\|_{H^4}$,
these maps are uniformly bi-Lipschitz with bounded second derivatives.
Pullback by $T_r$ is uniformly bounded on $H^4$. Indeed, for
$j=1,2$, the $H^2$ norm of $(\nabla^j f)\circ T_r$ is bounded by
$C\|f\|_{H^4}$ by substitution and the chain rule. Sobolev embedding
therefore bounds the factors multiplying $\nabla^3G$ and $\nabla^4G$
in $L^\infty$.

Finally, symmetry gives $|\Re T_{\lambda r}(X+it)|\ge |X|/2$.
By \eqref{eq:cartdecay}, the derivatives of $P$ through order five
at these points are bounded by $Ce^{-|X|/2}$. Thus
\[
 \|P\circ T_r-P\|_{H^4(\SD)}
 \le \int_0^1\|(\nabla P\circ T_{\lambda r})\cdot G\|_{H^4(\SD)}
               \dd\lambda
 \le CD^{3/2}\|r\|_{H^4}.
\]
Here an undifferentiated $G$ is bounded by
$C(D+|X|)\|r\|_{H^4}$, and at most one factor involves a third
or fourth derivative of $G$, which we estimate in $L^2$.
The remaining images in $Q_{s_0}$ have total $H^4(\SD)$ norm at
most $Ce^{-3D}$ by \eqref{eq:cartdecay}. This proves
\eqref{eq:oldneighborhood}, increasing $N$ if necessary.
Finally, since $\|Q_s-Q_{s_0}\|_2\le C|s-s_0|$, the derivative
of $s\mapsto\ip{u-Q_s}{Z_s}$ is negative and bounded away from
zero in a fixed neighborhood of $s_0$ for $D$ large. By
\eqref{eq:oldneighborhood} we may therefore change $s_0$ by at
most $CD^Ne^{-2D}$ to impose the orthogonality condition. The same
estimate holds at the new center with a possibly larger constant.
As $D^Ne^{-2D}=o(e^{-3D/2})$, the wave lies in \eqref{eq:tube}.
The conclusion follows from Proposition~\ref{prop:root}.
\end{proof}

\subsection{Asymptotics of the small waves}
Recall $a$ and $c_U$ from \eqref{eq:rates} and \eqref{eq:tails}.

\begin{lemma}\label{lem:leading}
Along $\Cwave_{\rm loc}$ the estimates \eqref{eq:spikelimit} hold
as $\delta\downarrow0$, and
$E\to\frac12\|\nabla U\|_{L^2(\R^2)}^2$. Moreover,
\begin{equation}\label{eq:surfaceasym}
 \lim_{\delta\downarrow0}
 \left\|\delta^{1/2}e^{2/\delta}\eta+
       \frac{\sqrt\pi\,c_U^2}{\alpha\sqrt g}\,e^{-a|\cdot|}\right\|_{L^\infty(\R)}=0 .
\end{equation}
\end{lemma}
\begin{proof}
Put $s=s_D$. By \eqref{eq:qsize}, \eqref{eq:wsize} and
\eqref{eq:sbound},
\[
 \|u-U\|_{H^4(\SD)}
 \le C\left(e^{-D}+|s_D|+D^2e^{-2D}\right)\le Ce^{-D}.
\]
Applying the preceding composition estimate to $U$ gives
$\|U\circ T_r-U\|_{H^4(\SD)}\le CD^{3/2}\|r\|_{H^4}$. Hence
$\Psi(\delta\,\cdot)-U$ on $T_r(\SD)$ has $L^\infty$ and gradient
$L^2$ norms bounded by $Ce^{-D}$, using invariance of the Dirichlet
integral. These norms are also invariant under dilation in two
dimensions. The dilated surface is parametrized by
$(\Re T_r(X+iD),D+r(X))$. Its horizontal derivative $a_r$ differs
from one in $H^3$ by $O(\|r\|_{H^4})$. Therefore
\[
 \|\partial_x^j\eta\|_2\le C\delta^{3/2-j}\|r\|_{H^4},
                   \qquad 0\le j\le4,
\]
by applying $a_r^{-1}\partial_X$ successively and changing variables.
This gives $\|\eta\|_{H^4}\le CD^{9/2}e^{-2D}$ directly.
To sharpen this bound, take $k_0=4$ in \cite[Theorem 1.1]{EWZ},
as permitted by {\rm(A)} and elliptic regularity. By
Lemma~\ref{lem:identification} and uniqueness in \eqref{eq:tube},
\cite[(1.13)]{EWZ} applies to our wave and yields
$\|\eta\|_{H^4}\le CD^3e^{-2D}$.

The complement of the rescaled fluid lies outside a disk of radius
$D-o(1)$. The convergence of the kinetic energy follows from
\eqref{eq:cartdecay} and the gradient estimate just proved. The
two surface terms in \eqref{eq:energy} tend to zero since
$\sqrt{1+\eta'^2}-1\le\eta'^2/2$. This gives the stated limit of $E$.

To find the surface profile we first determine the limiting
distribution of the kinetic energy density on the surface.
Set $f_\delta(x)=|\nabla\Psi(x,1+\eta(x))|^2/2$ and
$m_D=D^{1/2}e^{-2D}$. By \eqref{eq:qtrace}, \eqref{eq:wsize}
and \eqref{eq:sbound}, the change of variables
$x=\delta\Re T_r(X+iD)$ gives
\begin{equation}\label{eq:fapprox}
 f_\delta(x)\dd x=\frac D2\, b_+(X,s_D)u_t(X,D)^2\dd X
        =\left(2D U_y(X,D)^2+e_D(X)\right)\dd X,\qquad
 \|e_D\|_1=o(m_D).
\end{equation}
In fact the top trace of $u_t$ differs from $2U_y(\cdot,D)$ in
$L^2$ by at most $C(e^{-3D}+D^2e^{-2D}+|s_D|e^{-D})$ by the
same trace estimate for $U_{yy}$. On squaring, the other factor
has norm at most $Ce^{-D}$ and $b_+-1=O(D^2e^{-2D})$.
By \eqref{eq:Iasym},
\[
 m_D^{-1}\int_\R f_\delta\dd x\longrightarrow 2\sqrt\pi\,c_U^2,\qquad
 m_D^{-1}\int_{|x|>\epsilon} f_\delta\dd x\longrightarrow0
        \quad(\epsilon>0).
\]
The second assertion follows by the same dominated convergence
argument with $|q|>c\epsilon\sqrt D$, since $|x|\le C\delta |X|$.

Let $G(x)=e^{-a|x|}/(2\alpha\sqrt g)$ be the Green function of
$g-\alpha^2\partial_x^2$ on the line. Then
\[
 \eta=-G*f_\delta+\alpha^2 G'*
             \left(\frac{\eta'}{\sqrt{1+\eta'^2}}-\eta'\right).
\]
The second term is bounded in $L^\infty$ by
$C\|G'\|_1\|\eta'\|_\infty^3=o(m_D)$. Since $G$ is bounded
and uniformly continuous, the two integral limits imply
$m_D^{-1}G*f_\delta\to2\sqrt\pi\,c_U^2G$ uniformly on $\R$.
Substituting the expression for $G$ yields \eqref{eq:surfaceasym}.
\end{proof}

\section{Compactness of bounded families}\label{sec:compact}

On the unbounded strip, the estimates of Lemma~\ref{lem:physical}
give compactness on bounded sets. The question is whether a nontrivial
wave can be recovered in the limit by translating to infinity.
As in \cite[Lemma 3.8]{CVWW}, we first reduce the matter to uniform
decay. Here the two rates in \eqref{eq:rates} determine where to
evaluate the flow force between two widely separated waves.
We shall also need the estimates on half-lines in
Section~\ref{sec:global}, where a bound on the moment suffices
regardless of the relative size of the rates.

\begin{proposition}\label{prop:compact}
Let $(\Psi_n,\eta_n,\delta_n)$ be nontrivial even solutions of
\eqref{eq:problem} with $\delta_n\to\delta_*>0$, and let $p_n$ be
given by \eqref{eq:vertical}. Suppose that
\begin{equation}\label{eq:compact-bounds}
  \sup_n\bigl(\|p_n\|_{H^5(S)}+\|\eta_n\|_{H^5(\R)}\bigr)<\infty,
  \qquad
  \inf_{n,x}(2+\eta_n(x))>0.
\end{equation}
Then $\{(p_n,\eta_n)\}$ is relatively compact in $\X$ if either
\begin{enumerate}
\item[(i)] $a<b(\delta_*)$, or
\item[(ii)] $a>b(\delta_*)$ and $\Psi_n>0$ in $\Omega_{\eta_n}$ for every $n$.
\end{enumerate}
In general, failure of relative compactness implies
that, along a subsequence, there exist $t_n\to+\infty$ for which
$(p_n(\cdot+t_n,\cdot),\eta_n(\cdot+t_n))$ converges to a nontrivial
solution at $\delta_*$ in the coordinates \eqref{eq:vertical}.
The convergence is weak in $H^5(S)\times H^5(\R)$ and strong in
$H^4$ on bounded substrips and intervals. No symmetry of the limit is assumed.
\end{proposition}

\begin{proof}
Set $h_n=-\eta_n$ and $b_*=b(\delta_*)$. By Lemma~\ref{lem:depression},
$0<h_n<2$. We use the notation
\[
  J_n(x)=[-1,1-h_n(x)],\qquad
  c_n(x,y)=\delta_n^{-2}\int_0^1\gamma'(s\Psi_n(x,y))\,ds .
\]
Thus $\Delta\Psi_n=c_n\Psi_n$, and the surface condition takes the form
\begin{equation}\label{eq:compact-surface}
 -h_n''+a^2(1+h_n'^2)^{3/2}h_n
   =\frac{(1+h_n'^2)^{3/2}}{2\alpha^2}
      |\nabla\Psi_n(x,1-h_n(x))|^2 .
\end{equation}

\medskip
\noindent\emph{Translated limits.}
Given any sequence of horizontal translations, we may pass to a
subsequence for which the translates of $(p_n,\eta_n)$ converge
weakly in $H^5(S)\times H^5(\R)$ by \eqref{eq:compact-bounds}.
Compact embedding on bounded rectangles and intervals gives strong
local convergence in $H^4$ and in $C^2$ up to the boundary.
Since the depth is bounded away from zero, we can pass to the limit
in the physical derivatives using \eqref{eq:vertical}. Thus the
limit solves \eqref{eq:problem} at $\delta_*$ and, by the global
Sobolev bounds, decays at infinity together with its first derivatives.

In particular, smallness of the displacement at a point controls the
velocity on the whole vertical section through that point. More
precisely, we claim that
\begin{equation}\label{eq:compact-small}
 \lim_{\varepsilon\downarrow0}
 \sup_{\substack{n,x\\ h_n(x)\le\varepsilon}}
 \left(
    |h_n'(x)|+
    \max_{y\in J_n(x)}
    \bigl(|\Psi_n(x,y)|+|\nabla\Psi_n(x,y)|\bigr)
 \right)=0 .
\end{equation}
Otherwise we could find sections $x_n$ with $h_n(x_n)\to0$ on which
the expression in parentheses stays bounded away from zero. We may
take the indices to tend to infinity, since each $h_n$ is strictly
positive and each wave decays at infinity. Translating by $x_n$ as
above, we obtain a nontrivial limit whose surface meets the line
$y=1$ at $x=0$. This contradicts Lemma~\ref{lem:depression}, as the
proof of strict depression applies without any symmetry assumption.
Since $\gamma'(0)=1$, it follows that $c_n$ is uniformly close to
$\delta_*^{-2}$ where $h_n$ is sufficiently small and $n$ is large.

\medskip
\noindent\emph{Estimates on intervals of small displacement.}
Let $I=(l,r)$ be an interval on which $h_n\le\varepsilon$, and put
\[
  E_\lambda(x)=e^{-\lambda(x-l)}+e^{-\lambda(r-x)},
  \qquad
  d_I(x)=\min\{x-l,r-x\}.
\]
If $I$ is a half-line we omit the exponential corresponding to the
infinite end. Throughout the following estimates we first fix the
exponents, then take $\varepsilon$ sufficiently small and $n$
sufficiently large. The constants are independent of $n$ and $I$.

For $0<\lambda<b_*$ we have
\begin{equation}\label{eq:compact-psi-upper}
 \max_{y\in J_n(x)}
 \bigl(|\Psi_n(x,y)|+|\nabla\Psi_n(x,y)|\bigr)
       \le C E_\lambda(x),\qquad x\in I .
\end{equation}
Indeed, fix $0<\theta<\pi/2$ so that
$\theta^2+\delta_*^{-2}>\lambda^2$. By \eqref{eq:compact-small}
we have $c_n>0$ and $\theta^2+c_n>\lambda^2$ in the fluid over $I$.
Thus $C\cos(\theta y)E_\lambda(x)$ is a supersolution for
$-\Delta+c_n$. Since $\cos(\theta y)\ge\cos\theta>0$ on $J_n(x)$,
we may choose $C$ independently of $I$ and $n$ so as to dominate
$|\Psi_n|$ on the finite vertical sides. On the bed and surface
$\Psi_n=0$, and at any infinite end $\Psi_n$ decays. Comparing
with $\pm\Psi_n$ gives the desired estimate for $\Psi_n$.

To estimate the gradient at distance at least one from the finite
ends, we apply the local interior and boundary $W^{2,q}$ estimates
for the Dirichlet problem with $q>2$ and use Sobolev embedding
\cite{GT}. Indeed, $E_\lambda$ varies by a bounded factor on unit
intervals, and \eqref{eq:compact-bounds} gives uniformly $C^2$
boundary charts of a common radius. Within unit distance of a
finite end, the uniform bound on $\nabla\Psi_n$ suffices.

It follows that for each $0<\mu<\min\{a,2\lambda\}$,
\begin{equation}\label{eq:compact-h-upper}
                      h_n(x)\le C E_\mu(x) \qquad (x\in I).
\end{equation}
In fact, \eqref{eq:compact-surface} and \eqref{eq:compact-psi-upper}
give $-h_n''+a^2h_n\le C E_{2\lambda}$ since $h_n\ge0$ and
$E_\lambda^2\le 2E_{2\lambda}$. The result follows by comparison
with a sufficiently large multiple of $E_\mu$, using $h_n<2$ at
the finite ends and decay at infinity.

We also need a lower bound when $l,r$ are finite and
$h_n(l)=h_n(r)=\varepsilon/2$. For any fixed $\nu>a$ we have
\begin{equation}\label{eq:compact-h-lower}
                    h_n(x)\ge\frac{\varepsilon}{4} E_\nu(x)
                    \qquad (x\in I).
\end{equation}
To see this, take $\varepsilon$ so small that
$a^2(1+h_n'^2)^{3/2}\le\nu^2$ by \eqref{eq:compact-small}.
Then $-h_n''+\nu^2h_n\ge0$ by \eqref{eq:compact-surface},
and the inequality holds at both endpoints.

\medskip
\noindent\emph{Reduction to a long interval.}
Suppose first that $h_n(x)\to0$ as $|x|\to\infty$ uniformly in $n$.
We can then apply \eqref{eq:compact-psi-upper} and
\eqref{eq:compact-h-upper} on two fixed exterior half-lines for
all sufficiently large $n$. Hence the $L^2$ tails of $p_n$ and
$\eta_n$ are uniformly small, the finitely many remaining terms
being treated separately. Local compactness now gives relative
compactness in $L^2(S)\times L^2(\R)$, and interpolation with
\eqref{eq:compact-bounds} yields relative compactness in $\X$.

It follows that if relative compactness fails, then, by evenness and
after passing to a subsequence, there exist $t_n\to+\infty$ with
$h_n(t_n)\ge c_0>0$. Translating by $t_n$ gives a limiting wave
whose depression at the origin is at least $c_0$, as asserted.

We show that this last possibility leads to a contradiction in
each of (i) and (ii). Fix $0<\varepsilon<c_0$ sufficiently small
for the estimates below. Of the components of
$\{x:h_n(x)>\varepsilon/2\}$, retain those on which $h_n$ attains
$\varepsilon$. Their total length is bounded by
$4\varepsilon^{-2}\|h_n\|_2^2$, while the Lipschitz bound on $h_n$
bounds each length from below by a positive constant depending
only on $\varepsilon$ and the uniform bounds. Thus their number
is bounded independently of $n$. As both $-t_n$ and $t_n$ belong
to their union, a longest gap between consecutive retained
components has length tending to infinity. Denoting such a gap by
$I_n=(l_n,r_n)$, we have
\begin{equation}\label{eq:compact-gap}
 r_n-l_n\longrightarrow\infty,\qquad
 h_n(l_n)=h_n(r_n)=\varepsilon/2,\qquad h_n\le\varepsilon
 \quad\text{on }I_n .
\end{equation}
Indeed, $h_n$ cannot reach $\varepsilon$ on any of the discarded
components. In what follows $E_\lambda$ and $d_{I_n}$ refer to
these endpoints.

\medskip
\noindent\emph{Case (i).}
Let $a<\nu<\lambda<b_*$. Choose $s_n$ so that $h_n$ attains its
minimum on $[l_n,r_n]$ at $s_n$. The uniform $L^2$ bound and
\eqref{eq:compact-gap} imply $h_n(s_n)\to0$. In particular, $s_n$
is interior for large $n$, and \eqref{eq:compact-h-lower} gives
$d_{I_n}(s_n)\to\infty$. The slope term in the flow force vanishes
at this section. Hence \eqref{eq:force}, $V(t)=O(t^2)$ near zero
and \eqref{eq:compact-psi-upper} give
\[
  g h_n(s_n)^2
    \le C\int_{J_n(s_n)}
       (|\nabla\Psi_n|^2+|\Psi_n|^2)(s_n,y)\,dy
    \le C E_\lambda(s_n)^2 .
\]
This contradicts \eqref{eq:compact-h-lower}, since
$E_\lambda(s_n)/E_\nu(s_n)\to0$.

\medskip
\noindent\emph{Case (ii).}
Here we shall evaluate the flow force at a minimum of the stream
function along $y=0$. Choose
\[
  b_*/2<\lambda<b_*<\sigma<\mu<\min\{a,2\lambda\}.
\]
We claim that
\begin{equation}\label{eq:compact-psi-lower}
                    \Psi_n(x,0)\ge c E_\sigma(x)
                    \qquad (x\in I_n)
\end{equation}
with $c>0$ independent of $n$. To prove this, choose $0<q<1$ so
close to $1$ that $(\pi/(2q))^2+\delta_*^{-2}<\sigma^2$.
By \eqref{eq:compact-small} we may take $\varepsilon$ small enough
at the outset that $\varepsilon<1-q$ and
$(\pi/(2q))^2+c_n<\sigma^2$ on $I_n\times(-q,q)$ for large $n$.
In particular, this rectangle lies in the fluid.

On the two vertical sides of the rectangle $\Psi_n$ is bounded
away from zero uniformly in $n$. Otherwise, translating to one
of the endpoints and taking a subsequence, we obtain a nonnegative
limiting stream function vanishing at an interior point with
$|y|\le q$. Harnack's inequality for equations with bounded
potential forces it to vanish identically. By the maximum principle
and decay, the homogeneous surface equation then gives zero
displacement, contrary to the depression $\varepsilon/2$ at the
endpoint. We can therefore compare $\Psi_n$ with the subsolution
$c\cos(\pi y/(2q))E_\sigma(x)$ of $-\Delta+c_n$ for $c>0$ small.
Since the latter vanishes on the horizontal sides, this proves
\eqref{eq:compact-psi-lower}.

Let $s_n$ minimize $\Psi_n(x,0)$ on $[l_n,r_n]$, and put
$m_n=\Psi_n(s_n,0)>0$. By \eqref{eq:compact-psi-upper} at the midpoint,
$m_n\to0$. Estimate \eqref{eq:compact-psi-lower} gives
$d_{I_n}(s_n)\to\infty$, so $\partial_x\Psi_n(s_n,0)=0$ for large $n$.
Combining \eqref{eq:compact-h-upper} and \eqref{eq:compact-psi-lower}
we find that
\begin{equation}\label{eq:compact-ratio}
  0\le\frac{h_n(s_n)}{m_n}
       \le C\frac{E_\mu(s_n)}{E_\sigma(s_n)}
       \longrightarrow0 .
\end{equation}
We now translate to this section and normalize the stream function
by its value at $(s_n,0)$. Put
\[
      u_n(x,y)=m_n^{-1}\Psi_n(s_n+x,y),\qquad
      H_n(x)=h_n(s_n+x).
\]
On bounded intervals $H_n\to0$ in $C^2$ by
\eqref{eq:compact-h-upper} and local compactness. Also
$c_n(s_n+x,y)\to\delta_*^{-2}$ uniformly on the corresponding fluid
sections by \eqref{eq:compact-psi-upper}.

As $m_n\to0$, the bounds in \eqref{eq:compact-bounds} give no direct
control of $u_n$. We give the details of the estimates up to the
free surface. Fix $R>0$. For large $n$ we have $1-H_n\ge3/4$ on
$[-R-4,R+4]$, and the translated potential is nonnegative and
uniformly bounded there. Since $u_n(0,0)=1$, Harnack's inequality
along $y=0$ bounds $u_n(x,0)$ uniformly for $|x|\le R+2$. Let
\[
       d=\min\{1+y,1-H_n(x)-y\}.
\]
We first show that $u_n(x,y)\le C_R d^{-K}$ for $|x|\le R+2$ and
some $K>0$ independent of $n$. Join $(x,0)$ to $(x,y)$ by a vertical
segment. The common Lipschitz bound implies that the distance to
the boundary at each point is bounded below by a fixed multiple
of the smaller vertical distance. The part of the segment where
the latter lies between $2^{-j-1}$ and $2^{-j}$ has length at most
$2^{1-j}$. It can be covered by a bounded number of overlapping
balls of radii comparable to $2^{-j}$ whose doubles lie in the
fluid. The entire chain thus has at most $C(1+|\log d|)$ balls.
Harnack's inequality on each ball has a common constant by the
bounds on the radii and on the potential. Iteration proves the claim.

Extend $u_n$ by zero across the bed and the free surface in this
slab. The extension is subharmonic. Indeed, the distributional
Laplacian equals $c_n(s_n+x,y)u_n\ge0$ in the fluid and has
boundary density $-\partial_\nu u_n\ge0$ by positivity and the
Dirichlet condition. Fix $0<\rho<1$ with $K\rho<1$. Integrating
the preceding estimate in $y$ gives a uniform bound on the integral
of $u_n^\rho$ over $|x|\le R+2$. To obtain a supremum bound, center
a unit ball at any point of $|x|\le R+1$ and denote the supremum
on the concentric ball of radius $t$ by $M(t)$. For $0<t<s<1$
the mean value inequality gives
\[
       M(t)\le C_R(s-t)^{-2} M(s)^{1-\rho}.
\]
Take $t=t_j=1-2^{-j-1}$ and $s=t_{j+1}$. On iterating, the
logarithm of the product of constants is bounded above by
$C_R\sum_{j\ge0}(1+j)(1-\rho)^j<\infty$, and the remaining
factor is at most $\max\{1,M(1)\}^{(1-\rho)^j}$ after $j$ steps.
For each fixed $n$ this tends to one, giving a bound for $M(1/2)$
independent of $n$.

The local interior and boundary $W^{2,q}$ estimates with $q>2$
now give relative compactness in $C^1$ on bounded closed substrips.
Here we identify the fixed strip with the translated fluid domains
by the maps
\[
   (x,y)\longmapsto (x,-1+(1+y)(1-H_n(x)/2)).
\]
These maps converge locally in $C^2$ to the identity. By diagonal extraction
we obtain a nonnegative limit $u$ satisfying
\[
   \Delta u=\delta_*^{-2}u\quad\text{on }\R\times(-1,1),\qquad
   u(x,\pm1)=0,\qquad u(0,0)=1,\qquad u_x(0,0)=0 .
\]
The last two identities follow by evaluating $u_n$ and
$\partial_x u_n$ at the origin, a fixed positive distance from the
boundary for all large $n$.

To identify this limit, set $e_j(y)=\sin(j\pi(y+1)/2)$ for $j\ge1$ and
$f_j(x)=\int_{-1}^1u(x,y)e_j(y)\,dy$. Integration by parts gives
\[
     f_j''=(\delta_*^{-2}+j^2\pi^2/4)f_j .
\]
Since $u\ge0$ and $|e_j|\le j e_1$, we have $|f_j|\le j f_1$.
But $f_1$ grows at most like $e^{b_*|x|}$ at either end. For
$j\ge2$ the two exponential solutions of the equation for $f_j$
each grow faster at one of the ends, so that $f_j=0$. Completeness
of the Dirichlet eigenfunctions and the data at the origin give
\[
                       u(x,y)=\cosh(b_*x)\cos(\pi y/2).
\]
Finally, evaluate \eqref{eq:force} at $s_n$ and divide by $m_n^2$.
By local $C^1$ convergence and $2V(t)=t^2+o(t^2)$ at zero, the
left hand side tends to
\[
  \int_{-1}^{1}
   \bigl(u_y^2-u_x^2+\delta_*^{-2}u^2\bigr)(0,y)\,dy
    =\frac{\pi^2}{4}+\delta_*^{-2}=b_*^2 .
\]
Since the slope term is nonpositive, the right hand side is at
most $g h_n(s_n)^2/m_n^2$, which tends to zero by
\eqref{eq:compact-ratio}. This contradiction completes the proof.
\end{proof}

The estimates on half-lines have two further consequences. The
first concerns the decay of a single wave and requires no comparison
between $a$ and $b(\delta)$.

\begin{corollary}[Decay of an individual wave]\label{cor:decay}
Let $(\Psi,\eta,\delta)$ be a solution in $\Oset$. For any
$0<\lambda<b(\delta)$ and $0<\mu<\min\{a,2\lambda\}$ we have
\[
 \begin{aligned}
 \sup_{-1\le y\le 1+\eta(x)}
    \big(|\Psi(x,y)|+|\nabla\Psi(x,y)|+|\omega(x,y)|\big)
       &\le C_\lambda e^{-\lambda|x|},\\
 |\eta(x)|+|\eta'(x)|+|\eta''(x)|
       &\le C_{\lambda,\mu}e^{-\mu|x|}.
 \end{aligned}
\]
The constants here may depend on the wave.
\end{corollary}
\begin{proof}
We may assume the wave is nontrivial. Since $\eta$ tends to zero
at both ends, we can apply \eqref{eq:compact-psi-upper} and
\eqref{eq:compact-h-upper} to the constant sequence on two exterior
half-lines. This gives the bounds for $\Psi,\nabla\Psi$ and $\eta$.
The estimate for $\omega$ follows from $\gamma(0)=0$ and boundedness
of $\Psi$, and that for $\eta''$ from \eqref{eq:compact-surface}.
The remaining estimate follows from the identity
\[
 \eta'(x)=\eta(x+1)-\eta(x)-\int_0^1(1-q)\eta''(x+q)\dd q .
\]
\end{proof}

We next determine the horizontal translations of the conformal map
at the two ends of the strip.

\begin{corollary}[The horizontal shifts]\label{cor:shift}
For the map of Proposition~\ref{prop:conformal} there are constants
$c_+=-c_-$ and $\nu>0$ such that, uniformly in $-1\le\beta\le1$,
\[
 Z(\zeta)=\zeta+c_\pm+O(e^{-\nu|\xi|}),\qquad
 Z'(\zeta)=1+O(e^{-\nu|\xi|})\qquad(\xi\to\pm\infty).
\]
For every nontrivial wave,
\begin{equation}\label{eq:shift}
 c_+-c_-=\frac12\int_{\R}\rho(\xi)\dd\xi<0 .
\end{equation}
\end{corollary}
\begin{proof}
In the notation of Section~\ref{sec:inverse}, let $y+w$ denote the
imaginary part of the inverse map. Fix $\mu$ as in
Corollary~\ref{cor:decay}, $0<\theta<\pi/2$ and
$0<\epsilon<\min\{\mu,\theta\}$. On each half of the fluid,
$Ce^{-\epsilon|x|}\cos(\theta y)$ is positive and superharmonic.
By Corollary~\ref{cor:decay} we can choose $C$ large enough to
dominate $|w|$ on the bed, the free surface and $x=0$. As $w$
vanishes at infinity, comparison gives the same bound throughout.
Applying the local boundary and interior $W^{2,q}$ estimates,
$q>2$, with the lift $\ell$ gives
$|\nabla w|=O(e^{-\epsilon|x|})$ since $\eta$ and its first two
derivatives obey the same bound.

Now $|X(\xi,\beta)|\ge c|\xi|$ as $X(0,\beta)=0$ and
$\inf X_\xi>0$. The formula for $Z'$ therefore gives the asserted
decay for some $\nu>0$. Integrating first horizontally and then
vertically shows that $Z(\zeta)-\zeta$ has limits $c_\pm$ independent
of $\beta$ with the same rate of convergence. The bed condition
makes these limits real and symmetry gives $c_+=-c_-$. Since
$A-1$ and $\rho$ are integrable, evaluating the Fourier multiplier
in \eqref{eq:DN} at zero gives
\[
 c_+-c_-=\int_\R(A-1)\dd\xi=\frac12\int_\R\rho\dd\xi .
\]
The sign follows from Lemma~\ref{lem:depression}.
\end{proof}

\section{Global bifurcation}\label{sec:global}
We now extend $\Cwave_{\rm loc}$ by the argument of
\cite[Section 3]{CVWW}. We first obtain a continuation theorem
allowing for loss of compactness and of Fredholmness. After
excluding these alternatives and the possibility of a closed
loop, we shall express blowup in physical variables.

To detect separation on the strip we place a weight on the
interior unknown. Leaving the surface equation unweighted avoids
the need for weighted bounds on the Dirichlet--Neumann operator. Put
\begin{equation}\label{eq:weight}
 \begin{aligned}
 m(\xi)&=(1+\xi^2)^{1/4},&
 \X_{c,m}&=\{(\varphi,\rho):(m\varphi,\rho)\in\X_c\},\\
 \Oset_{c,m}&=\Oset_c\cap(\X_{c,m}\times\R),&
 \Y_{c,m}&=\{(f,h):(mf,h)\in\Y_c\}.
 \end{aligned}
\end{equation}
We give $\X_{c,m}$ and $\Y_{c,m}$ the norms of $(m\varphi,\rho)$
in $\X_c$ and $(mf,h)$ in $\Y_c$, respectively. The inclusions
into the corresponding unweighted spaces are continuous.

\begin{lemma}\label{lem:weightedindex}
Every zero of $\F^c$ in $\Oset_c$ belongs to $\Oset_{c,m}$.
The map $\F^c:\Oset_{c,m}\to\Y_{c,m}$ is real analytic. At each
zero the weighted linearization, conjugated by multiplication of
the first component by $m$, is a compact perturbation of the
unweighted linearization. In particular, regular waves remain
regular in the weighted spaces.
\end{lemma}
\begin{proof}
For a single wave, Corollary~\ref{cor:decay} and the inequality
$|X(\xi,\beta)|\ge c|\xi|$ give exponential decay of $\varphi$.
On the other hand, $\varphi\in H^5(\Sigma)$ by
Corollary~\ref{cor:equiv}. Interpolating on unit rectangles gives
exponential decay of the local $H^4$ norms. Summing over the
rectangles, we find that $m\varphi\in H^4(\Sigma)$.

To verify analyticity, write $W=m\varphi$, $\ell=m'/m$ and
$\gamma_1(q)=\int_0^1\gamma'(tq)\dd t$. Then
\[
 m\F^c_1(m^{-1}W,\rho,\delta)
 =-\big((\partial_\xi-\ell)^2+\partial_\beta^2\big)W
   +\delta^{-2}|Z'|^2 W\gamma_1(m^{-1}W).
\]
The same algebra estimates as for \eqref{eq:Fc} give analyticity,
since $\gamma_1$ is real analytic and $m^{-1}$ and $\ell$ have
bounded derivatives of all orders. The second component is just
$\F^c_2(m^{-1}W,\rho,\delta)$.

In the conjugated derivative the first diagonal entry differs from
the unweighted one by
\[
 2\ell\partial_\xi+\ell'-\ell^2 .
\]
This is compact from $H^4(\Sigma)$ to $H^2(\Sigma)$ by local
compactness and decay of the coefficients and their derivatives.
The second diagonal entry is unchanged.

For the off-diagonal entries we use the fact that multiplication
by an $H^2$ function on the strip or the line defines a compact
operator from $H^s$ to $H^2$ whenever $s>2$. This follows by
approximating the multiplier in $H^2$ by smooth functions of
bounded support and applying Rellich's lemma and the algebra
property of $H^2$. The upper right entries before and after
conjugation are
\[
 k\longmapsto 2\delta^{-2}b\gamma(\varphi)
       \Re\!\left(\overline{Z'}\,
          (\partial_\beta+i\partial_\xi)\mathcal H k\right),
 \qquad b=1,\ m ,
\]
respectively. Both are compact, since $b\gamma(\varphi)\in H^2$
and the differentiated harmonic extension maps $H^4$ into $H^3$.
The lower left entries are compact by the trace bound into $H^{5/2}$
and the coefficient $J^{-1}\varphi_\beta(\cdot,1)$ in $H^2$,
with the additional factor $m^{-1}$ in the conjugated entry.
This proves the compact perturbation assertion. At a regular wave
the weighted linearization consequently has index zero. Its kernel
is contained in the kernel on the unweighted spaces, hence is
trivial. This gives invertibility.
\end{proof}

Proposition~\ref{prop:local} and Lemma~\ref{lem:weightedindex}
give regularity at each point of $\Cwave_{\rm loc}$ in the weighted
spaces. By uniqueness in the original spaces the local graphs given
by the weighted implicit function theorem agree with $\Cwave_{\rm loc}$.
Fix an interior point $(w_0,\delta_0')$ of this arc, where
$w=(\varphi,\rho)$, and put
\begin{equation}\label{eq:N}
 N(w,\delta)=\|w\|_{\X_{c,m}}+\delta+
 \frac{1}{\dist_{\X_{c,m}\times\R}((w,\delta),\partial\Oset_{c,m})} .
\end{equation}

\begin{theorem}[Global bifurcation]\label{thm:abstract}
There is a continuous curve
\[
 \Cwave=\{(w(t),\delta(t)):t\in\R\}
 \subset(\F^c)^{-1}(0)\cap\Oset_{c,m}
\]
through $(w_0,\delta_0')$ at $t=0$, containing $\Cwave_{\rm loc}$,
with the following properties.
\begin{enumerate}
\item[{\rm(a)}] On the first regular arc $\delta$ increases with $t$.
In the negative direction the curve follows the small graph down
to $\delta=0$.
\item[{\rm(b)}] $\F^c_w:\X_{c,m}\to\Y_{c,m}$ is Fredholm of index
zero at every point of $\Cwave$.
\item[{\rm(c)}] At each end one of the following alternatives holds,
where $N(t)=N(w(t),\delta(t))$.
\begin{itemize}
 \item[{\rm(A1)}] \textit{Blowup.} $N(t)\to\infty$.
 \item[{\rm(A2)}] \textit{Loss of compactness.} There exist
 $t_n$ tending to that end with $\sup_nN(t_n)<\infty$, but
 $(w(t_n),\delta(t_n))$ has no convergent subsequence in
 $\X_{c,m}\times\R$.
 \item[{\rm(A3)}] \textit{Loss of Fredholmness.} For a sequence
 $t_n$ tending to that end with bounded $N(t_n)$, the points
 $(w(t_n),\delta(t_n))$ converge in $\Oset_{c,m}$ to a zero
 where $\F^c_w$ is not Fredholm of index zero.
 \item[{\rm(A4)}] \textit{Closed loop.} The parametrization is periodic on that half-line.
\end{itemize}
\item[{\rm(d)}] The curve admits a real analytic reparametrization
locally at each of its points.
\item[{\rm(e)}] It is maximal among locally real analytic solution
curves through $(w_0,\delta_0')$ in $\Oset_{c,m}$ along which the
weighted linearization is Fredholm of index zero.
\end{enumerate}
\end{theorem}
\begin{proof}
We apply the global implicit function theorem
\cite[Theorem B.1]{CWW} with domain $\Oset_{c,m}$, range $\Y_{c,m}$
and parameter $\delta$. The required analyticity and invertibility
at $(w_0,\delta_0')$ were verified above. This gives
{\rm(b)}--{\rm(e)} and, by maximality, the inclusion
$\Cwave_{\rm loc}\subset\Cwave$.

To see {\rm(a)}, orient the distinguished arc through
$(w_0,\delta_0')$ by increasing $\delta$. Local uniqueness in
Proposition~\ref{prop:local} identifies this arc for decreasing
$\delta$ with the graph of small waves. It cannot terminate at a
positive value below $\delta_0'$, since every intervening point
of that graph is regular. As $\delta\downarrow0$ the distance to
the boundary of $\Oset_{c,m}$ tends to zero. We may therefore
parametrize this end so that $\delta(t)\to0$ as $t\to-\infty$.
\end{proof}

\subsection{Sign properties along the curve}\label{sec:sign}
The set of rest states is relatively closed in the zero set and,
by Lemma~\ref{lem:analytic}, relatively open there. Since $\Cwave$
is connected and contains nontrivial waves, it contains no rest
state. Hence $\eta<0$ on $\Cwave$ by Lemma~\ref{lem:depression}.
For positive spikes we can also determine the sign of $\Psi$.

\begin{lemma}\label{lem:positive}
Suppose $U>0$. On any connected set of nontrivial waves containing
a sufficiently small member of $\Cwave_{\rm loc}$, we have
$\Psi>0$ throughout the fluid.
\end{lemma}
\begin{proof}
Choose $\epsilon_0$ as in Lemma~\ref{lem:physical}. If
$\Psi^-=\max\{-\Psi,0\}$ is not zero and
$\|\Psi^-\|_\infty\le 2\epsilon_0$, testing the interior equation
with $-\Psi^-$ gives
\[
 0=\int_{\Om}\left(|\nabla\Psi^-|^2
           +\delta^{-2}\frac{\gamma(\Psi)}{\Psi}(\Psi^-)^2\right)
   \ge\int_{\Om}\left(|\nabla\Psi^-|^2+
                     \tfrac12\delta^{-2}(\Psi^-)^2\right),
\]
a contradiction. The quotient has its continuous value at zero.
Now $\|\Psi^-\|_\infty=\|\varphi^-\|_\infty$ depends continuously
on the wave. By Lemma~\ref{lem:leading} it tends to zero on
$\Cwave_{\rm loc}$ as $\delta\downarrow0$. The preceding estimate
excludes all values in $(0,2\epsilon_0]$, so this norm vanishes
on the connected set in question. Since $\Psi\equiv0$ would force
$\eta=0$, the interior Harnack inequality gives the strict sign.
\end{proof}

\subsection{Precompactness and Fredholmness}
To exclude {\rm(A2)} we reduce precompactness in the weighted
spaces to uniform decay of the free surface. We shall use the
same criterion again in the proof of Theorem~\ref{thm:global}.

\begin{lemma}[Compactness on the strip]\label{lem:tight}
Let $(\varphi_n,\rho_n,\delta_n)\in\Oset_c$ be nontrivial zeros
with $\sup_n\M_n<\infty$. If
\begin{equation}\label{eq:smalltail}
 \lim_{R\to\infty}\sup_n\sup_{|x|>R}|\eta_n(x)|=0 ,
\end{equation}
then the sequence is relatively compact in $\Oset_{c,m}$.
\end{lemma}
\begin{proof}
Let $K$ be a common bound for $\M_n$. From any subsequence,
Lemma~\ref{lem:physical} allows us to extract a further subsequence
satisfying \eqref{eq:compact-bounds} with $\delta_n\to\delta_*>0$.
Fix $0<\lambda<b(\delta_*)$ and $0<\mu<\min\{a,2\lambda\}$.
By \eqref{eq:smalltail} the estimates \eqref{eq:compact-psi-upper}
and \eqref{eq:compact-h-upper} hold on both half-lines outside
a fixed interval for all sufficiently large $n$. Since
$|X_n(\xi,\beta)|\ge c_K|\xi|$ by \eqref{eq:uniformmap}, we have
\[
 \sup_{|\beta|\le1}|\varphi_n(\xi,\beta)|+|\rho_n(\xi)|
       \le C e^{-\kappa|\xi|}
\]
for some $\kappa>0$. By Corollary~\ref{cor:equiv} the unweighted
$H^5$ norms are uniformly bounded. Interpolate the $L^2$ and $H^5$
bounds on $I_j=(j,j+1)$ and $P_j=I_j\times(-1,1)$, $j\in\mathbb Z$.
The interpolation constants are independent of $j$. The derivatives
of $m$ through order four are bounded by $C(1+|j|)^{1/2}$ there,
so
\begin{equation}\label{eq:weightedtail}
 \|m\varphi_n\|_{H^4(P_j)}+\|\rho_n\|_{H^4(I_j)}
 \le C(1+|j|)^{1/2}e^{-\kappa |j|/5}.
\end{equation}
The square of the right hand side is summable in $j$. Thus
Rellich's lemma on bounded rectangles and intervals gives, by a
diagonal argument, convergence of a subsequence in $\X_{c,m}$.
The lower bound for $A_n$ in \eqref{eq:uniformmap} passes to the
limit by \eqref{eq:DN} and Sobolev embedding. In particular the
limit belongs to $\Oset_{c,m}$.
\end{proof}

\begin{corollary}[Precompactness]\label{cor:noA2}
Alternative {\rm(A2)} of Theorem~\ref{thm:abstract} cannot occur.
\end{corollary}
\begin{proof}
Suppose $N(t_n)\le K$. Then $\|w(t_n)\|_{\X_{c,m}}\le K$ and
$K^{-1}\le\delta_n\le K$, since the distance to the boundary is
at most $\delta_n$. We claim that $\inf_{n,\xi}A_n(\xi)>0$. If
this fails, pass to a subsequence with $d_n=\inf A_n\to0$. For
large $n$ replacing $\rho_n$ by $\rho_n/(1-d_n)$ gives a point of
$\partial\Oset_{c,m}$. Indeed, the infimum of the new horizontal
derivative is zero and all the intermediate profiles have strictly
positive infimum. The distance to this point is at most
$d_n\|\rho_n\|_{H^4}/(1-d_n)\to0$, a contradiction. By
Lemma~\ref{lem:injective} and \eqref{eq:DN} we conclude that
$c_K\le\Re Z_n'\le|Z_n'|\le C_K$. Taking $j=0$ in
\eqref{eq:confcontrol} gives a uniform bound on $\M_n$.

It remains to prove \eqref{eq:smalltail}. Although $\rho_n$ carries
no weight, the Bernoulli condition relates it to a trace of the
weighted unknown. In fact, $\|m\varphi_n\|_{H^4}\le K$ gives
\[
 |\varphi_{n,\beta}(\xi,1)|\le C_K m(\xi)^{-1}.
\]
With $x=X_{n,+}(\xi)$ we have $|x|\le C_K|\xi|$ and thus
\[
 |\nabla\Psi_n(x,1+\eta_n(x))|^2
    =\frac{|\varphi_{n,\beta}(\xi,1)|^2}{J_n(\xi)}
    \le \frac{C_K}{1+|x|}.
\]
Here $J_n$ denotes the surface metric in \eqref{eq:metric}.
Since $|\eta_n'|\le C_K$, the equation for $h_n=-\eta_n\ge0$
in \eqref{eq:compact-surface} gives
\[
 -h_n''+a^2 h_n\le C_K(1+|x|)^{-1}.
\]
The convolution of the right hand side with $e^{-a|\cdot|}/(2a)$
tends to zero at both ends and bounds every $h_n$ from above by
comparison. This proves \eqref{eq:smalltail}, and
Lemma~\ref{lem:tight} excludes {\rm(A2)}.
\end{proof}

For alternative {\rm(A3)} we need the Fredholm property at a
limiting wave. The point here is that the variation of the
curvature contains a nonlocal term of order two. We retain this
term in the principal part of the surface operator.

\begin{proposition}\label{prop:conffred}
At every zero in $\Oset_c$ the operator
$\F^c_{(\varphi,\rho)}:\X_c\to\Y_c$ is Fredholm of index zero.
\end{proposition}
\begin{proof}
We begin with the diagonal entry coming from the surface equation.
Let $\mathcal T$ denote the Hilbert transform with symbol
$-i\operatorname{sgn} k$. Then
\[
 \mathcal N r'=\mathcal T r''+\mathcal R r',\qquad
 \widehat{\mathcal R f}(k)=|k|(\coth(2|k|)-1)\widehat f(k).
\]
The last multiplier is bounded at zero and decays exponentially at
infinity. In particular it is bounded on every Sobolev space. For a
variation $r$ of $\rho$, the terms of order two in the derivative of
the second equation in \eqref{eq:Fc} are
\[
 -\alpha^2 J^{-3/2}\big(A r''-\rho'\mathcal N r'\big).
\]
The remaining terms, apart from $gr$, are multiples of $r'$ and
$\mathcal N r$ with coefficients in $H^2(\R)$. Indeed the coefficients
arising from the curvature contain $\rho''$ or $A'$, and those from
the kinetic energy contain $\varphi_\beta(\cdot,1)^2$.

By the compact multiplication property in the proof of
Lemma~\ref{lem:weightedindex}, and since $A-1,\rho'\in H^3(\R)$ and $\inf A>0$,
we deduce that
\[
 \F^c_{2\rho}=P(g-\alpha^2\partial_\xi^2)+K,\qquad
 P=J^{-3/2}(A-\rho'\mathcal T),
\]
where $K:H^4_e(\R)\to H^2_e(\R)$ is compact. This includes the
term $g(I-P)$, since $1-J^{-3/2}A$ and $J^{-3/2}\rho'$ belong
to $H^2(\R)$.

To see that $P$ has index zero on $H^2_e(\R)$, we first show
that $[\mathcal T,d]$ is compact on $H^2(\R)$ for $d\in H^2(\R)$.
By approximation it suffices to take $d\in C^\infty_c(\R)$.
In Fourier variables, after conjugation by $1-\partial_\xi^2$, its
kernel is a constant multiple of
\[
 \frac{1+k^2}{1+l^2}
 (\operatorname{sgn} k-\operatorname{sgn} l)\widehat d(k-l).
\]
This is square integrable, since on its support $|k-l|=|k|+|l|$
up to a null set. Now $A\pm t\rho'\mathcal T$ preserve evenness
for $0\le t\le1$. Their products in either order equal multiplication
by $A^2+t^2\rho'^2$ modulo compact operators, by the commutator
estimate and $\mathcal T^2=-I$. This multiplier is invertible on
$H^2_e(\R)$, as it is bounded away from zero and differs from one
by an $H^3$ function. Hence $A-t\rho'\mathcal T$ is Fredholm
throughout the homotopy and has the index of multiplication by $A$,
namely zero. The same holds for $P$, and hence for $\F^c_{2\rho}$
since $g-\alpha^2\partial_\xi^2:H^4_e(\R)\to H^2_e(\R)$ is an
isomorphism.

The interior diagonal entry is a compact perturbation of the
Dirichlet isomorphism $-\Delta+\delta^{-2}$ on the strip, since
$|Z'|^2\gamma'(\varphi)-1\in H^2(\Sigma)$. Both off-diagonal
entries are compact by the proof of Lemma~\ref{lem:weightedindex}.
The full operator is therefore Fredholm of index zero.
\end{proof}

\begin{lemma}[Global Fredholmness]\label{lem:noA3}
Alternative {\rm(A3)} of Theorem~\ref{thm:abstract} cannot occur.
\end{lemma}
\begin{proof}
At the limiting zero the unweighted linearization is Fredholm
of index zero by Proposition~\ref{prop:conffred}. Conjugation of
the weighted linearization gives a compact perturbation of it by
Lemma~\ref{lem:weightedindex}. The index therefore remains zero
at the limit.
\end{proof}

\subsection{The closed loop alternative}
We use the behavior at the concentrating end to rule out {\rm(A4)}.
\begin{lemma}\label{lem:noA4}
The curve of Theorem~\ref{thm:abstract} is not a closed loop.
Consequently {\rm(A1)} occurs at its positive end.
\end{lemma}
\begin{proof}
Theorem~\ref{thm:abstract}(a) excludes periodicity on the negative
half-line. Suppose that the parametrization is periodic on the
positive half-line with period $T$. Let $K$ be the image of $[0,T]$.
Then $K\cap\Cwave_{\rm loc}$ contains the initial point and is
relatively closed in $\Cwave_{\rm loc}$ by compactness of $K$.

To see that the intersection is relatively open, take any point
in it. By periodicity this point is attained at some $t>0$.
By Proposition~\ref{prop:local} and Lemma~\ref{lem:weightedindex}
it is regular in the weighted spaces, so that the nearby solutions
form a unique graph over $\delta$. The continuation constructed
in the proof of \cite[Theorem B.1]{CWW} traverses this graph
without reversing direction at a regular point. Thus $K$ contains
a neighborhood of the point in $\Cwave_{\rm loc}$. Connectedness
now gives $\Cwave_{\rm loc}\subset K$, contradicting
$\min_K\delta>0$ since the small arc extends down to $\delta=0$.
This excludes {\rm(A4)}. Corollary~\ref{cor:noA2} and
Lemma~\ref{lem:noA3} exclude {\rm(A2)} and {\rm(A3)}, respectively.
\end{proof}

\subsection{Uniform regularity}
We now bound $N$ in terms of the physical quantities in
\eqref{eq:single}.
\begin{lemma}\label{lem:uniformglobal}
For every $K>0$ there exists $C_K$ such that every nontrivial
zero of \eqref{eq:Fc} satisfying $\M+\mathcal I(\eta)^{1/2}\le K$
obeys
\begin{equation}\label{eq:uniformglobal}
 \|m\varphi\|_{H^4(\Sigma)}+\|\rho\|_{H^4(\R)}+
 \delta+\delta^{-1}+(\inf A)^{-1}+N(w,\delta)\le C_K .
\end{equation}
\end{lemma}
\begin{proof}
By Lemma~\ref{lem:physical} and Proposition~\ref{prop:conformal}
we already have uniform bounds on $\delta,\delta^{-1}$ and
$(\inf A)^{-1}$. To apply Lemma~\ref{lem:tight}, observe that
for $x>0$,
\[
 |\eta(x)|^2\le2\|\eta'\|_2\|\eta\|_{L^2(x,\infty)}
       \le 2\|\eta'\|_2\,x^{-1/2}\mathcal I(\eta)^{1/2}.
\]
The analogous estimate holds on the left. Hence every sequence
of such solutions satisfies \eqref{eq:smalltail} and, by
Lemma~\ref{lem:tight}, has a subsequence converging in
$\Oset_{c,m}$. Since $N$ is continuous there, it is uniformly
bounded on the family. This proves \eqref{eq:uniformglobal}.
\end{proof}

\subsection{Proof of the main theorem}
\begin{proof}[\normalfont\bfseries Proof of Theorem~\ref{thm:global}]
Proposition~\ref{prop:local} and Theorem~\ref{thm:abstract} give
the curve and its local analytic parametrizations. Each solution
is physical by Lemma~\ref{lem:injective}, which gives an injective
map of the closed strip with $\inf\Re Z'>0$. Nontriviality and the
sign assertions follow from Section~\ref{sec:sign}, and regularity,
finite energy and decay from Lemma~\ref{lem:physical} and
Corollaries~\ref{cor:equiv} and \ref{cor:decay}.

By Theorem~\ref{thm:abstract}(a), the negative end follows the
small arc down to $\delta=0$. Lemmas~\ref{lem:identification}
and \ref{lem:leading} identify these waves with those of
\cite{EWZ} and give \eqref{eq:spikelimit} and the limit of the
energy. At the positive end, Lemma~\ref{lem:noA4} gives
\begin{equation}\label{eq:proper}
 \lim_{t\to+\infty}N(w(t),\delta(t))=\infty .
\end{equation}
If \eqref{eq:single} failed, we could find $t_n\to+\infty$ for
which $\M(t_n)+\mathcal I(\eta(t_n))^{1/2}$ stays bounded.
Lemma~\ref{lem:uniformglobal} would then contradict \eqref{eq:proper}.

Finally suppose $\alpha/\sqrt g\ge2/\pi$. If $\M(t_n)$ stays
bounded along some sequence $t_n\to+\infty$, we obtain
\eqref{eq:compact-bounds} and, on passing to a subsequence,
$\delta(t_n)\to\delta_*>0$ by Lemma~\ref{lem:physical}. Now
$a\le\pi/2<b(\delta_*)$, so Proposition~\ref{prop:compact}(i)
gives relative compactness of $(p_n,\eta_n)$ in $\X$. Since
$H^4(\R)$ embeds continuously into $C_0(\R)$, a finite covering
argument gives \eqref{eq:smalltail}. Lemma~\ref{lem:tight} yields
a subsequence converging in $\Oset_{c,m}$, again contrary to
\eqref{eq:proper}.
\end{proof}

\begin{remark}
In Proposition~\ref{prop:compact}(i) the surface slope vanishes
at the chosen section. In part {\rm(ii)} its contribution to the
flow force has a favorable sign. At $a=b(\delta_*)$ neither argument
excludes separation, though \eqref{eq:single} still holds.

Suppose $U>0$ and let $t_n\to+\infty$ with $\M(t_n)$ bounded.
By Lemma~\ref{lem:physical}, the sequence $\delta(t_n)$ lies in
a compact subinterval of $(0,\infty)$. Let $\delta_*$ be any
subsequential limit. If $a\ne b(\delta_*)$, Lemma~\ref{lem:positive}
and Proposition~\ref{prop:compact}(i)--(ii) give relative compactness
in $\X$ along that subsequence. As in the preceding proof, this
implies \eqref{eq:smalltail} and hence, by Lemma~\ref{lem:tight},
contradicts \eqref{eq:proper}. Thus every subsequential limit
satisfies $a=b(\delta_*)$. By \eqref{eq:rates} we necessarily have
\[
 \frac{g}{\alpha^2}>\frac{\pi^2}{4}
 \qquad\text{and}\qquad
 \delta(t_n)\longrightarrow
 \left(\frac{g}{\alpha^2}-\frac{\pi^2}{4}\right)^{-1/2}.
\]
\end{remark}

\section*{Acknowledgement}
The research was supported by the National Natural Science Foundation of China (No. 12301133, 12401134), the Postdoctoral Science Foundation of China (No. 2024T170353) and the Young Elite Scientists Sponsorship Program by JSAST.

\end{document}